\pdfoutput=1
\documentclass[11pt,oneside,leqno]{amsart}

\usepackage{etoolbox}
\makeatletter
\patchcmd{\@setauthors}{\MakeUppercase{\authors}}{\textsc{\authors}}
  {}{\PackageWarning{amsart}{Could not apply small caps to the author names}}

\input{size11.clo}
\normalparindent=\parindent
\normaltopskip=\topskip
\linespacing=\baselineskip
\AtBeginDocument{%
  \setlength{\leftmargini}{2.5em}%
  \setlength{\labelsep}{.5em}%
  \setlength{\labelwidth}{\dimexpr\leftmargini-\labelsep\relax}}
\def\thm@space@setup{\thm@preskip=\topsep \thm@postskip=\topsep}

\let\ams@seccntformat\@seccntformat
\renewcommand{\@seccntformat}[1]{%
  \ifstrequal{#1}{subsection}{\thesubsection\quad}{\ams@seccntformat{#1}}}
\renewcommand{\subsection}{\@startsection{subsection}{2}{\z@}%
  {-3.25ex plus -1ex minus -.2ex}{1.5ex plus .2ex}{\normalfont\large\bfseries}}
\renewcommand{\paragraph}{\@startsection{paragraph}{4}{\z@}%
  {3.25ex plus 1ex minus .2ex}{-1em}{\normalfont\normalsize\bfseries\let\@addpunct\@gobble}}

\renewcommand{\ps@plain}{\ps@empty
  \def\@oddfoot{\normalfont\hfil\thepage\hfil}\let\@evenfoot\@oddfoot}
\let\ps@firstpage\ps@plain
\newcommand{\ps@running}{%
  \ps@plain
  \def\@oddhead{\hfil\normalfont\footnotesize\scshape
    \ifodd\c@page
      Cram\'er-type moderate deviations under local dependence%
    \else
      \shortauthors
    \fi
    \hfil}%
  \let\@evenhead\@oddhead}
\makeatother
\usepackage[margin=1in]{geometry}
\usepackage{amssymb,mathtools}
\usepackage[numbers,sort&compress]{natbib}
\usepackage{microtype}
\usepackage{mathrsfs}
\usepackage{aliascnt}
\usepackage[colorlinks=true,linkcolor=blue,citecolor=blue,urlcolor=blue]{hyperref}
\usepackage[nameinlink,noabbrev]{cleveref}

\hypersetup{
  pdftitle={A sharper Cramer-type moderate deviation bound under local dependence},
  pdfauthor={Zhi-Jun Cai, Jin-Dong Zhang, Zhuo-Song Zhang}
}

\allowdisplaybreaks
\numberwithin{equation}{section}
\newtheorem{theorem}{Theorem}[section]
\newaliascnt{proposition}{theorem}

\aliascntresetthe{proposition}
\newaliascnt{lemma}{theorem}
\newtheorem{lemma}[lemma]{Lemma}
\aliascntresetthe{lemma}
\newaliascnt{corollary}{theorem}

\aliascntresetthe{corollary}

\theoremstyle{definition}
\newaliascnt{definition}{theorem}

\aliascntresetthe{definition}
\newaliascnt{example}{theorem}

\aliascntresetthe{example}

\newaliascnt{remark}{theorem}
\newtheorem{remark}[remark]{Remark}
\aliascntresetthe{remark}

\newcommand{\R}{\mathbb R}
\newcommand{\N}{\mathbb N}
\newcommand{\E}{\mathbb E}
\newcommand{\Pp}{\mathbb P}
\newcommand{\Var}{\operatorname{Var}}
\newcommand{\Cov}{\operatorname{Cov}}
\newcommand{\1}{\mathbf 1}
\newcommand{\cI}{\mathcal I}
\newcommand{\abs}[1]{\lvert#1\rvert}
\newcommand{\norm}[1]{\lVert#1\rVert}
\newcommand{\dd}{\,\mathrm d}

\title{A sharper Cram\'er-type moderate deviation
  bound under local dependence}
\author{Zhi-Jun Cai}
\address{Department of Statistics and Data Science,
  The Chinese University of Hong Kong,
  Shatin, Hong Kong SAR, China}
\email{zhijuncai@cuhk.edu.hk}

\author{Jin-Dong Zhang}
\address{Department of Statistics and Data Science,
  Southern University of Science and Technology,
  Shenzhen, 518055, China}
\email{12431115@mail.sustech.edu.cn}

\author{Zhuo-Song Zhang}
\address{Department of Statistics and Data Science and Shenzhen International
  Center for Mathematics, Southern University of Science and Technology,
  Shenzhen, 518055, China}
\email{zhangzs3@sustech.edu.cn}


\begin{document}

\begin{abstract}
In this paper, we establish a sharper Cram\'er-type moderate deviation bound for sums of locally dependent random variables with finite exponential moments.
Our proof is based on Stein's method, the conjugate method and a recursive argument.
As applications, we obtain Cram\'er-type moderate deviation bounds for sums and constrained $U$-statistics under graph dependency, as well as for multilinear Rademacher polynomials.
\end{abstract}

\maketitle

\section{Introduction and main result}\label{sec:main}

Let $\xi_{1},\ldots,\xi_{n}$ be independent centered random variables with $\sum_{i=1}^{n}\E\xi_{i}^{2}=n$, and put $W=n^{-1/2}\sum_{i=1}^{n}\xi_{i}$.
Suppose that $\max_{1\le i\le n}\E e^{t_{0}\abs{\xi_{i}}}\le b_{0}$ for some $t_{0}>0$ and $b_{0}<\infty$.
Then the classical Cram\'er-type moderate deviation bound \citep{Cramer1938,Linnik1961,Petrov1975,ChenFangShao2013} takes the form
\begin{equation}\label{eq:intro-classical}
 \biggl|\frac{\Pp(W>z)}{1-\Phi(z)}-1\biggr|
 \le Cn^{-1/2}(1+z^{3}),
 \qquad 0\le z\le cn^{1/6},
\end{equation}
where $\Phi$ denotes the standard normal distribution function and $c,C>0$ depend only on $t_{0}$ and $b_{0}$.
In particular, $\Pp(W>z)/(1-\Phi(z))\to1$ uniformly on $[0,a_{n}]$ whenever $a_{n}=o(n^{1/6})$.
It is natural to ask to what extent \eqref{eq:intro-classical} remains valid when the independence assumption is relaxed.

For sums of dependent random variables, bounds on the error of normal approximation have been obtained in the Wasserstein distance
\citep{BarbourKaronskiRucinski1989,ChenGoldsteinShao2011,Fang2019,LiuAustern2023}
and in the Kolmogorov distance \citep{ChenShao2004,CaiShaoZhang2026}.
Since $1-\Phi(z)$ decreases rapidly as $z$ increases, a uniform bound on the absolute error $\abs{\Pp(W>z)-(1-\Phi(z))}$ may give little information about the relative error for large $z$.
It is therefore of interest to obtain Cram\'er-type moderate deviation bounds for sums of dependent random variables.
\citet{Ghosh1975} and \citet{Heinrich1982} obtained early results on moderate deviations for sums of $m$-dependent random variables.
\citet{Raic2007} obtained large deviation bounds for decomposable random variables via Stein's method.
\citet{ChenFangShao2013} derived Cram\'er-type moderate deviation bounds from Stein identities.
Subsequent work includes results for sums of local statistics \citep{FangLuoShao2020} and unbounded exchangeable pairs \citep{Zhang2023}.
More recently, \citet{LiuLiuLu2026} obtained higher-order expansions for sums of bounded random variables under local dependence.

In this paper, we study Cram\'er-type moderate deviations for sums of locally dependent random variables with finite exponential moments.
Write $[n]=\{1,\ldots,n\}$. Let $X_{1},\ldots,X_{n}$ be real-valued random variables, and put
\begin{equation}\label{eq-tt-01}
 W:=\sum_{i\in [n]}X_{i}.
\end{equation}
We assume that
\begin{equation}\label{eq:centering}
 \E X_{i}=0 \quad\text{for every } i\in[n]
 \quad\text{and}\quad \Var(W)=1.
\end{equation}
\citet{LiuZhang2023} established a Cram\'er-type moderate deviation bound for $W$ under the following local dependence conditions introduced by \citet{ChenShao2004}.
\begin{itemize}
\item[(LD1)] For each $i\in[n]$, there is a set $A_{i}\subseteq[n]$ containing $i$ such that $X_{i}$ is independent of $(X_{k})_{k\notin A_{i}}$.
\item[(LD2$^{\prime}$)] For each $i\in[n]$, there is a set $B_{i}$ with $A_{i}\subseteq B_{i}\subseteq[n]$ such that $(X_{k})_{k\in A_{i}}$ is independent of $(X_{k})_{k\notin B_{i}}$.
\end{itemize}
In particular, Theorem~2.1 of \citet{LiuZhang2023} yields \eqref{eq:intro-classical} if each $B_{i}$ intersects at most a fixed number of the sets $B_{j}$ and
\[
 \max_{i\in[n]}\E\exp\biggl\{t_{0}\sqrt{n}\sum_{k\in B_{i}}\abs{X_{k}}\biggr\}\le b_{0}
\]
for some fixed $t_{0}>0$ and $b_{0}<\infty$.
However, since (LD2$^{\prime}$) involves the entire collection $(X_{k})_{k\in A_{i}}$, the sets $B_{i}$ may have to be large (cf.~\Cref{rem:walsh-comparison}).
It is therefore natural to consider the following weaker condition.
\begin{itemize}
\item[(LD2)] For each $i\in[n]$ and $j\in A_{i}$, there is a set $A_{ij}$ with $A_{i}\subseteq A_{ij}\subseteq[n]$ such that $(X_{i},X_{j})$ is independent of $(X_{k})_{k\notin A_{ij}}$.
\end{itemize}
Condition (LD2$^{\prime}$) implies (LD2) by taking $A_{ij}=B_{i}$ for every $j\in A_{i}$.
Under (LD2), the sets $A_{ij}$ may vary with $j$ and can be much smaller than $B_{i}$.
For similar local dependence conditions, see \citet{BarbourKaronskiRucinski1989} and \citet{Fang2019}.
\citet{FangKoike2023} developed a general approach to Cram\'er-type moderate deviations based on $p$-Wasserstein bounds.
As an application, they obtained a moderate deviation bound under (LD1) and (LD2) involving $L$ and logarithmic factors in $n$, where $L$ is the number of groups in a partition of the summands such that the random variables within each group are independent (see their Theorem~5.3).

In this paper, we establish a Cram\'er-type moderate deviation bound
under (LD1) and (LD2) in terms of the exponential moments
of $X_{i}$ and the sizes of the local dependence neighborhoods.

\begin{theorem}\label{thm:main}
Let $W$ be defined by \eqref{eq-tt-01}, and suppose that \eqref{eq:centering}, (LD1) and (LD2) hold. Assume that for some $\alpha>0$,
\begin{equation}\label{eq:cramer-condition}
 M_{i}:=\E e^{\alpha\abs{X_{i}}}<\infty
 \qquad\text{for every }i\in[n].
\end{equation}
Put
\begin{equation}\label{eq:B0-def}
 \beta:=\frac{1}{\alpha^{3}}
 \sum_{i\in[n]}\sum_{j\in A_{i}}\sum_{k\in A_{ij}}
          (M_{i}+M_{j}+M_{k}).
\end{equation}
Then there exist absolute constants $c,C>0$ such that
\begin{equation}\label{eq:main-bound}
 \biggl|\frac{\Pp(W>z)}{1-\Phi(z)}-1\biggr|
 \le C \beta(1+z^{3})
 \qquad\text{for all }0\le z\le c\beta^{-1/3}.
\end{equation}
\end{theorem}

\begin{remark}\label{rem:independent}
In the setting of \eqref{eq:intro-classical}, put $X_{i}=\xi_{i}/\sqrt{n}$.
By independence, (LD1) and (LD2) hold with $A_{i}=A_{ii}=\{i\}$ for every $i\in[n]$.
Taking $\alpha=t_{0}\sqrt{n}$, we have $M_{i}\le b_{0}$ and hence $\beta=3\alpha^{-3}\sum_{i=1}^{n}M_{i}\le 3b_{0}/(t_{0}^{3}\sqrt{n})$.
Thus \Cref{thm:main} recovers the classical bound \eqref{eq:intro-classical} for independent summands, with $c$ and $C$ depending only on $t_{0}$ and $b_{0}$.
Both the rate and the range are optimal in general \citep{Cramer1938,Petrov1975}.

More generally, the same rate and range hold under (LD1)
and (LD2) if $\alpha\asymp\sqrt{n}$,
$\max_{i\in[n]}M_{i}=O(1)$ and
\[
 \sum_{i\in[n]}\sum_{j\in A_{i}}\abs{A_{ij}}=O(n).
\]
\end{remark}

Our proof combines Stein's method with  a recursive argument and the conjugate method.
Stein's method, introduced by \citet{Stein1972}, provides
a general approach to distributional approximation through
a characterizing equation for the target distribution.
It has proved particularly useful in normal approximation
for dependent random variables
\citep{Bolthausen1984,RinottRotar1997,ChenShao2004}.
For a general account of Stein's method and its applications,
see \citet{ChenGoldsteinShao2011}.  Recursive arguments have been widely used in conjunction
with Stein's method to derive Berry--Esseen bounds in normal approximation
\citep{ChenRollin2010,Fang2016,
	ChenRollinXia2021}.
The conjugate method of \citet{Cramer1938} is a classical
tool for studying moderate and large deviations.
The basic idea is to reduce the estimation of tail
probabilities to a normal approximation problem through
an exponential change of measure
\citep{Petrov1975,DoringJansenSchubert2022}.

As applications, we establish Cram\'er-type moderate
deviation bounds for sums of random variables with a
dependency graph and for constrained $U$-statistics
of such random variables. We further consider
multilinear Rademacher polynomials with independent
random coefficients and derive a moderate deviation
bound in terms of the vertex degrees of the associated
hypergraph.

Throughout this paper, we use the following notation.
For a finite set $A$, both $\abs A$ and $\#A$ denote its cardinality. For a real-valued random variable $\xi$ and $p\ge1$, let $\norm{\xi}_{p}=(\E\abs{\xi}^{p})^{1/p}$. For positive sequences $(a_{n})$ and $(b_{n})$, we write $a_{n}\lesssim b_{n}$, or equivalently $b_{n}\gtrsim a_{n}$, if $a_{n}\le Cb_{n}$ for some $C>0$ independent of $n$, and $a_{n}\asymp b_{n}$ if both $a_{n}\lesssim b_{n}$ and $b_{n}\lesssim a_{n}$. The letters $c$ and $C$ denote positive constants that may change from line to line, with any dependence on parameters specified in the statement concerned.

The rest of this paper is organized as follows.
We present these applications in \Cref{sec:applications}.
The proofs of the main theorem and of the results in
\Cref{sec:applications} are deferred to
\Cref{sec:proof-main,sec:proofs}, respectively.

\section{Applications}\label{sec:applications}
In this section, we apply \Cref{thm:main} to derive
Cram\'er-type moderate deviation bounds for sums of
random variables with a dependency graph, constrained
$U$-statistics of such random variables and multilinear
Rademacher polynomials on hypergraphs.

\subsection{Graph dependency}\label{subsec:dependency-graphs}

Let $G=(V,E)$ be a finite simple graph and let $\{X_{i}:i\in V\}$ be real-valued random variables. We call $G$ a dependency graph for this family if the vectors $(X_{i})_{i\in A}$ and $(X_{j})_{j\in B}$ are independent whenever $A$ and $B$ are disjoint subsets of $V$ with no edge joining them.
For recent Berry--Esseen bounds under graph dependency,
see \citep{JanischLehericy2024,CaiShaoZhang2026,Janisch2026}.

For bounded random variables with a sparse dependency
graph, \citet{FerayMeliotNikeghbali2016} obtained precise
moderate deviation asymptotics under additional assumptions
on the second and third cumulants.
For unbounded random variables, \citet[Theorem~5.3 and
Example~5.2]{FangKoike2023} obtained a Cram\'er-type
moderate deviation bound.

\filbreak
Applying \Cref{thm:main}, we have the following theorem.
\begin{theorem}\label{thm:dependency-graph}
Let $G=(V,E)$ be a dependency graph for $\{X_{i}:i\in V\}$, let $W:=\sum_{i\in V}X_{i}$, and assume that $\E X_{i}=0$ for every $i\in V$ and $\Var(W)=1$. Suppose $M_{i}:=\E e^{\alpha\abs{X_{i}}}<\infty$ for every $i\in V$ and some $\alpha>0$. Put
\[
 \beta_{G}:=\frac{1}{\alpha^{3}}\sum_{i\in V}M_{i}
                   \sum_{j\in\Gamma(i)}\abs{\Gamma(i)\cup\Gamma(j)},
\]
where $\Gamma(i):=\{i\}\cup\{j\in V:\{i,j\}\in E\}$
for each $i\in V$.
Then there exist absolute constants $c,C>0$ such that
\begin{equation}\label{eq:dependency-graph-individual}
 \biggl|\frac{\Pp(W>z)}{1-\Phi(z)}-1\biggr|
 \le C \beta_{G}(1+z^{3}),\qquad 0\le z\le c \beta_{G}^{-1/3}.
\end{equation}
\end{theorem}

\begin{remark}\label{rem:graph-comparison}
Let $n:=\abs{V}$ and $d:=\max_{i\in V}\abs{\Gamma(i)}$.
Suppose that $\max_{i\in V}M_{i}\le b_{0}$ for some
fixed $b_{0}\ge1$. Then
\[
 \beta_{G}\le\frac{2b_{0}}{\alpha^{3}}
 \sum_{i\in V}\abs{\Gamma(i)}^{2}
 \le\frac{2b_{0}nd^{2}}{\alpha^{3}}.
\]
In particular, if $\alpha\asymp\sqrt{n}$, then
$\beta_{G}=O(d^{2}/\sqrt{n})$.
Compared with \citet[Theorem~5.3 and Example~5.2]{FangKoike2023},
we retain the quadratic dependence on $d$ while removing
the logarithmic factors in $n$.
\end{remark}

\subsection{Constrained \texorpdfstring{$U$}{U}-statistics}\label{subsec:constrained-U}

For each $n$, let $H_{n}=([n],E_{n})$ be a dependency graph for
the real-valued observations $X_{1},\ldots,X_{n}$.
Write $\Gamma_{H_{n}}(i)$ for the closed neighborhood of $i$ in $H_{n}$.
Fix an integer $\ell\ge1$ and let $f:\R^{\ell}\to\R$ be a
measurable function, not necessarily symmetric.
For a constraint vector
$\mathbf d=(d_{1},\ldots,d_{\ell-1})\in(\N\cup\{\infty\})^{\ell-1}$,
define the constrained $U$-statistic
\begin{equation}\label{eq:constrained-U-def}
 U_{n}(f;\mathbf d)
 :=\sum_{\mathbf i\in\cI_{n}(\mathbf d)}
 f(X_{i_{1}},\ldots,X_{i_{\ell}}),
\end{equation}
where
\begin{equation}\label{eq:constrained-index-set}
 \cI_{n}(\mathbf d)
 :=\bigl\{(i_{1},\ldots,i_{\ell}):
 1\le i_{1}<\cdots<i_{\ell}\le n,
 \ i_{j+1}-i_{j}\le d_{j}\text{ for }1\le j<\ell
 \bigr\}.
\end{equation}
If $d_{j}=\infty$ for all $1\le j<\ell$ and $f$ is symmetric,
then $U_{n}(f;\mathbf d)$ reduces to the usual $U$-statistic
of order $\ell$.
Cram\'er-type moderate deviations for nondegenerate
$U$-statistics of independent and identically distributed
random variables have been extensively studied
\citep{MalevichAbdalimov1979,Vandemaele1983,Aleskeviciene1990,
BorovskikhWeber2003,FangLuoShao2020}.

Constrained $U$-statistics were studied by \citet{Janson2023}
in connection with pattern matching in random strings and permutations.
For stationary $m$-dependent sequences, he established a central
limit theorem and, in the nondegenerate case, a Berry--Esseen
bound for bounded kernels.
Under the same nondegeneracy assumption,
\citet[Theorem~3.9]{CaiShaoZhang2026} obtained Berry--Esseen bounds
for kernels with finite fourth moments.
For Berry--Esseen bounds for $U$-statistics under graph dependency,
see also \citet[preprint version, Section~5.2]{JanischLehericy2024}.

To specify the normalization, split $[\ell]$ into consecutive
blocks by cutting after each $j$ with $d_{j}=\infty$.
The number of blocks is
\begin{equation}\label{eq:rD-def}
 r_{\mathbf d}
 :=1+\#\{j\in[\ell-1]:d_{j}=\infty\}.
\end{equation}
Define the normalized variance and the standardized statistic by
\[
 \sigma_{n}^{2}:=n^{1-2r_{\mathbf d}}\Var\bigl(U_{n}(f;\mathbf d)\bigr),
 \qquad
 W_{n}:=\frac{U_{n}(f;\mathbf d)-\E U_{n}(f;\mathbf d)}
 {n^{r_{\mathbf d}-1/2}\sigma_{n}}
 \quad(\sigma_{n}>0).
\]
Assume that there exist $t_{0}>0$ and $b_{0}\ge1$ such that, uniformly over $n$ and $\mathbf i\in\cI_{n}(\mathbf d)$,
\begin{equation}\label{eq:constrained-cramer}
 \E\exp\bigl\{t_{0}\abs{f(X_{i_{1}},\ldots,X_{i_{\ell}})
 -\E f(X_{i_{1}},\ldots,X_{i_{\ell}})}\bigr\}\le b_{0}.
\end{equation}

Applying \Cref{thm:main}, we obtain the following Cram\'er-type
moderate deviation bound.

\begin{theorem}\label{thm:constrained-U}
Fix $\ell$ and $\mathbf d$ and assume \eqref{eq:constrained-cramer}.
For each $n$ with $\sigma_{n}>0$, put
\begin{equation}\label{eq:constrained-Delta}
 \Delta_{n}:=\frac{1}{n^{3/2}\sigma_{n}^{3}}
 \sum_{i=1}^{n}\abs{\Gamma_{H_{n}}(i)}^{2}.
\end{equation}
Then there exist positive constants $c$ and $C$, depending only
on $\ell$, $\mathbf d$, $t_{0}$ and $b_{0}$, such that
\begin{equation}\label{eq:constrained-U-general}
 \biggl|\frac{\Pp(W_{n}>z)}{1-\Phi(z)}-1\biggr|
 \le C\Delta_{n}(1+z^{3}),
 \qquad 0\le z\le c\Delta_{n}^{-1/3}.
\end{equation}
\end{theorem}

\begin{remark}\label{rem:constrained-fixed-m}
In the setting of \Cref{thm:constrained-U}, suppose
that $X_{1},\ldots,X_{n}$ form an $m$-dependent sequence,
where $m$ may depend on $n$. Then we may take
$E_{n}=\{\{i,j\}:1\le i<j\le n,\,j-i\le m\}$.
Since $\abs{\Gamma_{H_{n}}(i)}\le 2m+1$
for every $i\in[n]$, \eqref{eq:constrained-U-general} holds with
$\Delta_{n}$ replaced by $(2m+1)^{2}/(\sqrt{n}\,\sigma_{n}^{3})$.
Suppose further
that $m$ is fixed and $\sigma_{n}^{2}\ge c_{1}$ for some
constant $c_{1}>0$. Then
\begin{equation}\label{eq:constrained-U-bound}
 \biggl|\frac{\Pp(W_{n}>z)}{1-\Phi(z)}-1\biggr|
 \le Cn^{-1/2}(1+z^{3}),
 \qquad 0\le z\le cn^{1/6},
\end{equation}
where $c$ and $C$ may also depend on $m$ and $c_{1}$.
For a general dependency graph $H_{n}$, \eqref{eq:constrained-U-bound} holds if
$\sigma_{n}^{2}\ge c_{1}$ and
$n^{-1}\sum_{i=1}^{n}\abs{\Gamma_{H_{n}}(i)}^{2}\le c_{2}$
for some constants $c_{1},c_{2}>0$, where $c$ and $C$ may
also depend on $c_{1}$ and $c_{2}$.

In particular, suppose that the observations are i.i.d. and
$f$ is symmetric. Taking $d_{j}=\infty$ for all $1\le j<\ell$
in \eqref{eq:constrained-U-bound}, we recover the classical
Cram\'er-type moderate deviation results of \citet{Vandemaele1983}
for bounded kernels and of \citet[Corollary~1]{Aleskeviciene1990}
for kernels of order two satisfying Cram\'er's condition.

To the best of our knowledge, the bound in
\eqref{eq:constrained-U-bound} is new in this generality for constrained
$U$-statistics under graph dependency.
\end{remark}

\begin{remark}\label{rem:exact-constraints}
We may also consider the exactly constrained
$U$-statistics studied by \citet{Janson2023}.
In this case, the inequality $i_{j+1}-i_{j}\le d_{j}$
in \eqref{eq:constrained-index-set} is replaced by
the equality $i_{j+1}-i_{j}=d_{j}$ whenever
$d_{j}<\infty$.
A similar argument shows that the conclusion of
\Cref{thm:constrained-U} holds in this case as well.
\end{remark}

\subsection{Multilinear Rademacher polynomials on hypergraphs}\label{subsec:rademacher-hypergraphs}

Let $([m],\mathcal F)$ be a hypergraph with
$\mathcal F\subseteq 2^{[m]}\setminus\{\varnothing\}$.
Assign a symmetric Rademacher random variable $\xi_{v}$ to each
vertex $v$ and a real-valued random variable $Z_{S}$ with finite
second moment to each hyperedge $S$. Assume that the random variables
$\xi_{v}$, $v\in[m]$, and $Z_{S}$, $S\in\mathcal F$, are mutually
independent. For $\xi:=(\xi_{1},\ldots,\xi_{m})$,
let $Y_{S}(\xi):=\prod_{v\in S}\xi_{v}$ denote the Walsh character
associated with $S$. We consider the multilinear Rademacher polynomial
\begin{equation}\label{eq:rademacher-XS}
 W:=\sum_{S\in\mathcal F}X_{S},\qquad
 X_{S}:=Z_{S}Y_{S}(\xi),\quad S\in\mathcal F.
\end{equation}

Polynomials of the form \eqref{eq:rademacher-XS} arise
in monochromatic subgraph counts \citep{ManiMikulincer2026}.
Random coefficients arise naturally in diluted $p$-spin
models \citep{MezardRicciTersenghiZecchina2003}.
When the coefficients are deterministic and all hyperedges
have the same size, $W$ is a homogeneous sum.
Normal approximation has been studied for homogeneous
sums of fixed order \citep{deJong1990,DoblerKrokowski2019}
and general Rademacher
functionals \citep{NourdinPeccatiReinert2010,
KrokowskiReichenbachsThaele2016}.
For multilinear polynomials with random coefficients,
\citet[Theorem~3.9]{DecreusefondVuong2026} obtained a
Wasserstein bound that applies to \eqref{eq:rademacher-XS}
when $\Var(W)=1$ and the $Z_{S}$ have finite fourth moments.

\citet{DelbaenHovhannisyan2018} obtained moderate deviation
asymptotics for lacunary Walsh series.
Cram\'er-type moderate deviation bounds have been obtained
for homogeneous sums of independent sub-Gaussian random variables
with deterministic coefficients \citep[Section~3.3]{FangKoike2023}
and for Rademacher functionals
\citep[Theorem~3.1]{ButzekEichelsbacherRednoss2024}.

Returning to \eqref{eq:rademacher-XS}, we condition on
$(Z_{S})_{S\in\mathcal F}$ and use the orthogonality of the
Walsh characters to obtain
\[
 \E X_{S}=0,\qquad \E(X_{S}X_{T})=0\quad(S\ne T),\qquad
 \Var(W)=\sum_{S\in\mathcal F}\E Z_{S}^{2}.
\]
We choose the neighborhoods in (LD1) and (LD2) as follows.
For each $v\in[m]$, let $\mathcal M_{v}:=\{S\in\mathcal F:v\in S\}$
and let $d_{v}:=\abs{\mathcal M_{v}}$ denote the degree of $v$.
For each $S\in\mathcal F$, choose $v(S)\in\arg\min_{v\in S}d_{v}$
and put $A_{S}:=\mathcal M_{v(S)}$. For each
$T\in A_{S}\setminus\{S\}$, choose
$w(S,T)\in\arg\min_{w\in S\triangle T}d_{w}$. Define
\begin{equation}\label{eq:rademacher-neighborhoods}
 A_{ST}:=
 \begin{cases}
  \mathcal M_{v(S)}, & \text{if } T=S,\\
  \mathcal M_{v(S)}\cup\mathcal M_{w(S,T)}, & \text{if } T\in A_{S}\setminus\{S\}.
 \end{cases}
\end{equation}
With these neighborhoods, \Cref{thm:main} yields the following result.

\begin{theorem}\label{thm:rademacher-hypergraph}
Let $W$ be given by \eqref{eq:rademacher-XS} with $\Var(W)=1$, and assume that $M_{S}:=\E e^{\alpha\abs{X_{S}}}=\E e^{\alpha\abs{Z_{S}}}<\infty$ for every $S\in\mathcal F$ and some $\alpha>0$. Put
\[
 \beta_{\mathcal F}:=\frac{1}{\alpha^{3}}
 \sum_{S\in\mathcal F}\sum_{T\in A_{S}}\sum_{U\in A_{ST}}
          (M_{S}+M_{T}+M_{U}).
\]
Then there exist absolute constants $c,C>0$ such that
\begin{equation}\label{eq:rademacher-bound}
 \biggl|\frac{\Pp(W>z)}{1-\Phi(z)}-1\biggr|
 \le C\beta_{\mathcal F}(1+z^{3}),
 \qquad 0\le z\le c\beta_{\mathcal F}^{-1/3}.
\end{equation}
\end{theorem}

\begin{remark}\label{rem:walsh-comparison}
In the setting of \Cref{thm:rademacher-hypergraph}, write
$N:=\abs{\mathcal F}$, $p_{*}:=\max_{S\in\mathcal F}\abs{S}$
and $d_{*}:=\max_{v\in[m]}d_{v}$.
Suppose now that there exist fixed constants $c_{0},C_{0}>0$
such that
\[
 \min_{S\in\mathcal F}\sqrt N\,\E\abs{Z_{S}}\ge c_{0}
 \quad\text{and}\quad
 \max_{S\in\mathcal F}\E e^{c_{0}\sqrt N\abs{Z_{S}}}\le C_{0}.
\]
The intersection graph $G=(V,E)$, where
\[
 V:=\mathcal F,\qquad
 E:=\bigl\{\{S,T\}:S,T\in\mathcal F,\ S\ne T,\ S\cap T\ne\varnothing\bigr\},
\]
is a dependency graph for $\{X_{S}:S\in\mathcal F\}$, with closed neighborhoods $\Gamma(S)=\bigcup_{v\in S}\mathcal M_{v}$ satisfying $\abs{\Gamma(S)}\le p_{*}d_{*}$. For any $S\in\mathcal F$, we may choose the neighborhoods in (LD1) and (LD2$^{\prime}$) for $X_{S}$ as follows.
\[
 \begin{aligned}
 \mathcal A_{S}&=A_{S}=\mathcal M_{v(S)},
 &\qquad \abs{\mathcal A_{S}}&\le d_{*},\\
 \mathcal B_{S}&=\bigcup_{T\in \mathcal A_{S}}\Gamma(T)
          =\bigcup_{T\in \mathcal A_{S}}\bigcup_{v\in T}\mathcal M_{v},
 &\qquad \abs{\mathcal B_{S}}&\le p_{*}d_{*}^{2}.
 \end{aligned}
\]
For $a_{N},b\ge 1$ satisfying
$\max_{S\in\mathcal F}\E\exp\{a_{N}
 \sum_{T\in\mathcal B_{S}}\abs{X_{T}}\}\le b$,
the error parameter in \citet[Theorem~2.1]{LiuZhang2023} is
$\delta_{N}:=(\kappa^{2}/a_{N})(1+\theta_{N}^{6})$,
where $\theta_{N}:=\sqrt{bN}/a_{N}$ and
$\kappa:=\max_{S\in\mathcal F}
\abs{\{T\in\mathcal F:\mathcal B_{S}\cap\mathcal B_{T}\ne\varnothing\}}$.
Let $D:=\max_{S\in\mathcal F}\abs{\mathcal B_{S}}$.
With $\beta_{\mathcal F}$ and $\beta_{G}$ as in
\Cref{thm:rademacher-hypergraph} and \Cref{thm:dependency-graph},
respectively, we have
\begin{equation}\label{eq:walsh-comparison}
 \begin{aligned}
 \inf_{\alpha>0}\beta_{\mathcal F}
 &\asymp\frac{1}{\sqrt N}\frac{1}{N}\sum_{S\in\mathcal F}\sum_{T\in A_{S}}\abs{A_{ST}}
 \lesssim\frac{d_{*}^{2}}{\sqrt N},\\[2mm]
 \inf_{\alpha>0}\beta_{G}
 &\asymp\frac{1}{\sqrt N}\frac{1}{N}\sum_{S\in\mathcal F}\abs{\Gamma(S)}^{2}
 \lesssim\frac{p_{*}^{2}d_{*}^{2}}{\sqrt N},\\[2mm]
 \inf_{a_{N},b}\delta_{N}
 &\gtrsim\frac{D^{9}}{\sqrt N},
 \end{aligned}
\end{equation}
where the last infimum is taken over all admissible pairs
$(a_{N},b)$, the first two upper bounds follow by taking
$\alpha=c_{0}\sqrt N$ and using $\abs{A_{S}}\le d_{*}$,
$\abs{A_{ST}}\le 2d_{*}$ and $\abs{\Gamma(S)}\le p_{*}d_{*}$,
and the last bound follows from Jensen's inequality
and $D\le\kappa$.
Since $d_{*}\le D$, it follows from
\eqref{eq:walsh-comparison} that, for the above choices
of neighborhoods,
\[
 \inf_{\alpha>0}\beta_{\mathcal F}
 =o\biggl(\inf_{a_{N},b}\delta_{N}\biggr)
 \quad\text{as }D\to\infty.
\]
Moreover, the upper bound for $\beta_{\mathcal F}$ in
\eqref{eq:walsh-comparison} has no explicit dependence
on the maximum order $p_{*}$.
\end{remark}

\section{Proof of Theorem~\ref{thm:main}}\label{sec:proof-main}

In this section, we first establish four preliminary
lemmas under the assumption that the $X_{i}$ are bounded.
We then use these lemmas, together with a truncation
argument, to prove \Cref{thm:main}.

For $i\in[n]$ and $U\subseteq[n]$, put $\omega_{i}:=M_{i}^{1/3}/\alpha$ and $\omega(U):=\sum_{k\in U}\omega_{k}$, and choose $C_{i}\in\{A_{i}\}\cup\{A_{ji}:j\in[n],\,i\in A_{j}\}$ minimizing $\omega(C_{i})$. By (LD1) and (LD2), $X_{i}$ is independent of $(X_{k})_{k\notin C_{i}}$, $\omega(C_{i})\le\omega(A_{i})$, and $\omega(C_{j})\le\omega(A_{ij})$ for every $j\in A_{i}$. When $X_{1},\ldots,X_{n}$ are bounded, for $\theta=(\theta_{1},\ldots,\theta_{n})\in\R^{n}$ define
\[
  Z(\theta):=\E\exp\Biggl(\sum_{i=1}^{n}\theta_{i}X_{i}\Biggr),\qquad
  \frac{\mathrm d\Pp_{\theta}}{\mathrm d\Pp}
  :=\frac{1}{Z(\theta)}\exp\Biggl(\sum_{i=1}^{n}\theta_{i}X_{i}\Biggr).
\]
Write $\E_{\theta}$ for the expectation under $\Pp_{\theta}$, and set $\norm{\xi}_{p,\theta}:=(\E_{\theta}\abs{\xi}^{p})^{1/p}$ for $p\ge1$. The first lemma establishes exponential moment bounds, a second-order approximation for the log-normalizer, and a marginal tail estimate under general coordinate tilts.

\begin{lemma}\label{lem:tilted-cgf}
Assume that $X_{1},\ldots,X_{n}$ are bounded and satisfy \eqref{eq:centering}, \textup{(LD1)}, \textup{(LD2)}, and \eqref{eq:cramer-condition}. There exist absolute constants $\delta_{0},d_{0},q_{0},C>0$ such that for all $\lambda\ge0$ with $\lambda^{3}\beta\le\delta_{0}$ and all $\theta\in\R^{n}$ with $\norm{\theta}_{\infty}\le\lambda$,
\begin{align}
  \E_{\theta}\exp\biggl(\frac{q_{0}\abs{X_{i}}}{\omega_{i}\bigl(1+d_{0}\lambda\omega(C_{i})\bigr)}\biggr)
  &\le 2\qquad\text{for all }i\in[n],\label{eq:lem1-subexp}\\
  \biggl|\log Z(\theta)-\frac{1}{2}\Var\Biggl(\sum_{i=1}^{n}\theta_{i}X_{i}\Biggr)\biggr|
  &\le C\beta\lambda^{3},\label{eq:lem1-cgf}
\end{align}
and, if $(2\lambda)^{3}\beta\le\delta_{0}$, then for all $i\in[n]$ and $u\ge0$,
\begin{equation}\label{eq:lem1-tail}
  \Pp_{\theta}\Bigl(\frac{\abs{X_{i}}}{\omega_{i}}
  >C\bigl(1+\lambda^{2}\sqrt{\omega(C_{i})\beta}\bigr)+u\Bigr)
  \le e^{-u/2}.
\end{equation}
\end{lemma}

\begin{proof}
By Jensen's inequality, $\sup_{x\ge1}x^{-1/3}\log x=3/e$, and the arithmetic--geometric mean inequality,
\begin{equation}\label{eq:sec4-budget}
  \E e^{\abs{X_{i}}/\omega_{i}}
  \le M_{i}^{M_{i}^{-1/3}}\le e^{3/e},\qquad
  \sum_{i\in[n]}\sum_{j\in A_{i}}\sum_{k\in A_{ij}}
  \omega_{i}\omega_{j}\omega_{k}
  \le\frac{\beta}{3}.
\end{equation}
Since $\omega(C_{i})\le\omega(A_{i})$ and $\omega(C_{j})\le\omega(A_{ij})$ for every $j\in A_{i}$, \eqref{eq:sec4-budget} further implies
\begin{equation}\label{eq:sec4-Ci-budget}
  \sum_{i\in[n]}\omega_{i}\omega(C_{i})^{2}
  \le\sum_{i\in[n]}\omega_{i}\omega(A_{i})^{2}
  \le\frac{\beta}{3},\qquad
  \sum_{i\in[n]}\sum_{j\in A_{i}}\omega_{i}\omega_{j}\omega(C_{j})
  \le\sum_{i\in[n]}\sum_{j\in A_{i}}\omega_{i}\omega_{j}\omega(A_{ij})
  \le\frac{\beta}{3}.
\end{equation}

We first prove \eqref{eq:lem1-subexp}. Fix an integer $p\ge1$ and put $v_{i}:=\sup_{\norm{\theta}_{\infty}\le\lambda}\omega_{i}^{-1}\norm{X_{i}}_{p,\theta}$. For fixed $i\in[n]$ and $\theta\in\R^{n}$ with $\norm{\theta}_{\infty}\le\lambda$, set $\theta^{(i)}:=(\theta_{k}\1_{\{k\notin C_{i}\}})_{k=1}^{n}$ and
\[
  \Lambda_{i}:=\sum_{j\in C_{i}}\theta_{j}X_{j}+\log Z(\theta^{(i)})-\log Z(\theta),
\]
so that $\mathrm d\Pp_{\theta}/\mathrm d\Pp_{\theta^{(i)}}=e^{\Lambda_{i}}$. By Minkowski's inequality,
\begin{equation}\label{eq:lem1-minkowski}
  \omega_{i}^{-1}\norm{X_{i}}_{p,\theta}
  \le\biggl\lVert\Bigl(\frac{\abs{X_{i}}}{\omega_{i}}-(\Lambda_{i})_{+}\Bigr)_{+}\biggr\rVert_{p,\theta}
     +\norm{\Lambda_{i}}_{p,\theta}.
\end{equation}
For the first term on the right-hand side of \eqref{eq:lem1-minkowski}, since $X_{i}$ is independent of $(X_{k})_{k\notin C_{i}}$, its law under $\Pp_{\theta^{(i)}}$ coincides with its law under $\Pp$. Hence, for every $x>0$,
\[
  \Pp_{\theta}\Bigl(\frac{\abs{X_{i}}}{\omega_{i}}-(\Lambda_{i})_{+}>x\Bigr)
  =\E_{\theta^{(i)}}\Bigl[e^{\Lambda_{i}}\1_{\{\abs{X_{i}}/\omega_{i}-(\Lambda_{i})_{+}>x\}}\Bigr]
  \le e^{-x}\E e^{\abs{X_{i}}/\omega_{i}}
  \le e^{3/e-x},
\]
and therefore
\[
  \biggl\lVert\Bigl(\frac{\abs{X_{i}}}{\omega_{i}}-(\Lambda_{i})_{+}\Bigr)_{+}\biggr\rVert_{p,\theta}
  =\biggl(\int_{0}^{\infty}px^{p-1}
   \Pp_{\theta}\Bigl(\frac{\abs{X_{i}}}{\omega_{i}}-(\Lambda_{i})_{+}>x\Bigr)\dd x\biggr)^{1/p}
  \le e^{3/(ep)}(p!)^{1/p}\le C_{1}p.
\]
For the second term in \eqref{eq:lem1-minkowski},
\[
  \norm{\Lambda_{i}}_{p,\theta}
  \le\sum_{j\in C_{i}}\abs{\theta_{j}}\norm{X_{j}}_{p,\theta}
     +\Biggl|\int_{0}^{1}\sum_{j\in C_{i}}\theta_{j}
      \E_{\theta^{(i)}+u(\theta-\theta^{(i)})}[X_{j}]\dd u\Biggr|
  \le 2\lambda\sum_{j\in C_{i}}\omega_{j}v_{j}.
\]
Substituting these two bounds into \eqref{eq:lem1-minkowski} and taking the supremum over $\norm{\theta}_{\infty}\le\lambda$ gives
\[
  v_{i}\le C_{1}p+2\lambda\sum_{j\in C_{i}}\omega_{j}v_{j}.
\]
By Cauchy--Schwarz and \eqref{eq:sec4-Ci-budget}, for any $U\subseteq[n]$ and $d_{0}>0$,
\begin{equation}\label{eq:lem1-mass}
  \lambda\sum_{j\in U}\omega_{j}\bigl(1+d_{0}\lambda\omega(C_{j})\bigr)
  =\lambda\omega(U)+d_{0}\lambda^{2}\sum_{j\in U}\omega_{j}\omega(C_{j})
  \le\lambda\omega(U)+d_{0}\sqrt{\lambda\omega(U)\cdot\lambda^{3}\beta}.
\end{equation}
Taking $U=C_{i}$, setting $d_{0}:=8$ and $\delta_{0}:=1/512$, and assuming $\lambda^{3}\beta\le\delta_{0}$, we obtain
\[
  \frac{v_{i}}{1+d_{0}\lambda\omega(C_{i})}
  \le C_{1}p+2\Bigl(\frac{1}{d_{0}}+\sqrt{d_{0}\delta_{0}}\Bigr)
      \max_{k\in[n]}\frac{v_{k}}{1+d_{0}\lambda\omega(C_{k})}
  =C_{1}p+\frac{1}{2}\max_{k\in[n]}\frac{v_{k}}{1+d_{0}\lambda\omega(C_{k})}.
\]
Taking the maximum over $i\in[n]$ yields $\omega_{i}^{-1}\norm{X_{i}}_{p,\theta}\le 2C_{1}p\bigl(1+d_{0}\lambda\omega(C_{i})\bigr)$ for all integers $p\ge1$, and summing the exponential series with $q_{0}:=(6eC_{1})^{-1}$ proves \eqref{eq:lem1-subexp}.

We next prove \eqref{eq:lem1-cgf}. Since $\lambda=0$ is trivial, assume $0<\lambda\le(\delta_{0}/\beta)^{1/3}$ and $\norm{\theta}_{\infty}\le\lambda$. Put $\eta_{1}:=q_{0}/16$, $J':=\{i\in[n]:\lambda\omega(A_{i})\le\eta_{1}\}$, and $\theta':=(\theta_{i}\1_{\{i\in J'\}})_{i=1}^{n}$. Then
\begin{align}
  \biggl|\log Z(\theta)-\frac{1}{2}\Var\Biggl(\sum_{i=1}^{n}\theta_{i}X_{i}\Biggr)\biggr|
  &\le\bigl|\log Z(\theta)-\log Z(\theta')\bigr|
     +\frac{1}{2}\Biggl|\Var\Biggl(\sum_{i=1}^{n}\theta_{i}X_{i}\Biggr)
       -\Var\Biggl(\sum_{i\in J'}\theta_{i}X_{i}\Biggr)\Biggr|\notag\\
  &\quad+\biggl|\log Z(\theta')-\frac{1}{2}\Var\Biggl(\sum_{i\in J'}\theta_{i}X_{i}\Biggr)\biggr|
  =:I_{1}+I_{2}+I_{3}.\label{eq:lem1-I123}
\end{align}
For $I_{1}$, by \eqref{eq:lem1-subexp}, $\omega(C_{i})\le\omega(A_{i})$, $\lambda\omega(A_{i})>\eta_{1}$ for $i\notin J'$, and \eqref{eq:sec4-Ci-budget},
\[
  I_{1}
  =\Biggl|\int_{0}^{1}\sum_{i\notin J'}\theta_{i}
    \E_{\theta'+u(\theta-\theta')}[X_{i}]\dd u\Biggr|
  \le C\lambda\sum_{i\notin J'}\omega_{i}\bigl(1+d_{0}\lambda\omega(A_{i})\bigr)
  \le C\lambda^{3}\sum_{i\notin J'}\omega_{i}\omega(A_{i})^{2}
  \le C\beta\lambda^{3}.
\]
For $I_{2}$, since $\E(X_{i}X_{j})=0$ whenever $j\notin A_{i}$ or $i\notin A_{j}$ by \textup{(LD1)} and $\abs{\E(X_{i}X_{j})}\le C\omega_{i}\omega_{j}$ by \eqref{eq:sec4-budget},
\begin{align*}
  I_{2}
  &=\frac{1}{2}\Biggl|\sum_{i=1}^{n}\sum_{j\in A_{i}}
    \theta_{i}\theta_{j}\bigl(1-\1_{\{i\in J',\,j\in J'\}}\bigr)\E(X_{i}X_{j})\Biggr|
   \le\lambda^{2}\sum_{i\notin J'}\sum_{j\in A_{i}}\abs{\E(X_{i}X_{j})}\\
  &\le C\lambda^{2}\sum_{i\notin J'}\omega_{i}\omega(A_{i})
   \le C\beta\lambda^{3}.
\end{align*}
For $I_{3}$, write $S':=\sum_{i\in J'}\theta_{i}X_{i}$ and $S'_{U}:=\sum_{k\in U\cap J'}\theta_{k}X_{k}$ for $U\subseteq[n]$. For $v\in[0,1]$ and $i\in J'$, condition (LD1) and $\E X_{i}=0$ give $\E_{v\theta'}[X_{i}e^{-vS'_{A_{i}}}]=0$, so
\[
  \E_{v\theta'}[X_{i}]
  =\E_{v\theta'}\bigl[X_{i}(1-e^{-vS'_{A_{i}}})\bigr]
  =v\sum_{j\in A_{i}\cap J'}\theta_{j}\int_{0}^{1}
   \E_{v\theta'}\bigl[X_{i}X_{j}e^{-uvS'_{A_{i}}}\bigr]\dd u.
\]
Multiplying by $\theta_{i}$, summing over $i\in J'$, and using $\Var(S')=\sum_{i\in J'}\sum_{j\in A_{i}\cap J'}\theta_{i}\theta_{j}\E(X_{i}X_{j})$, we obtain
\begin{align}
  I_{3}
  &\le\int_{0}^{1}\biggl|\frac{\mathrm d}{\mathrm dv}\log Z(v\theta')-v\Var(S')\biggr|\dd v\notag\\
  &\le\int_{0}^{1}v\sum_{i\in J'}\sum_{j\in A_{i}\cap J'}\lambda^{2}
      \int_{0}^{1}\bigl|\E_{v\theta'}\bigl[X_{i}X_{j}(e^{-uvS'_{A_{i}}}-1)\bigr]\bigr|\dd u\dd v\notag\\
  &\quad+\int_{0}^{1}v\sum_{i\in J'}\sum_{j\in A_{i}\cap J'}\lambda^{2}
      \bigl|\E_{v\theta'}\bigl[X_{i}X_{j}-\E(X_{i}X_{j})\bigr]\bigr|\dd v
  =:I_{31}+I_{32}.\label{eq:lem1-I31-32}
\end{align}
Every $k\in J'$ satisfies $\lambda\omega(C_{k})\le\lambda\omega(A_{k})\le\eta_{1}$, so $1+d_{0}v\lambda\omega(C_{k})\le1+8\eta_{1}\le2$ and \eqref{eq:lem1-subexp} gives $\E_{v\theta'}e^{q_{0}\abs{X_{k}}/(2\omega_{k})}\le2$. For any $U\subseteq[n]$ with $v\lambda\omega(U)\le\eta_{1}$, Jensen's inequality therefore yields $\E_{v\theta'}e^{8v\abs{S'_{U}}}\le2$ and $\norm{S'_{U}}_{4,v\theta'}\le C\lambda\omega(U)$. Hence, for $I_{31}$, H\"older's inequality and $\abs{e^{-x}-1}\le\abs{x}e^{\abs{x}}$ give
\[
  I_{31}
  \le\int_{0}^{1}Cv^{2}\lambda^{3}\sum_{i\in J'}\sum_{j\in A_{i}\cap J'}
      \omega_{i}\omega_{j}\omega(A_{i})\dd v
  \le C\beta\lambda^{3}.
\]
For $I_{32}$, if $v\lambda\omega(A_{ij})\le\eta_{1}$, then $\E_{v\theta'}\bigl[(X_{i}X_{j}-\E(X_{i}X_{j}))e^{-vS'_{A_{ij}}}\bigr]=0$ by (LD2), so
\[
  \bigl|\E_{v\theta'}\bigl[X_{i}X_{j}-\E(X_{i}X_{j})\bigr]\bigr|
  =\bigl|\E_{v\theta'}\bigl[(X_{i}X_{j}-\E(X_{i}X_{j}))(1-e^{-vS'_{A_{ij}}})\bigr]\bigr|
  \le Cv\lambda\omega_{i}\omega_{j}\omega(A_{ij}),
\]
whereas if $v\lambda\omega(A_{ij})>\eta_{1}$, then $\bigl|\E_{v\theta'}[X_{i}X_{j}-\E(X_{i}X_{j})]\bigr|\le C\omega_{i}\omega_{j}\le(C/\eta_{1})v\lambda\omega_{i}\omega_{j}\omega(A_{ij})$. Summing over $i,j$ and integrating over $v\in[0,1]$ yields $I_{32}\le C\beta\lambda^{3}$. Combining $I_{1},I_{2},I_{3}$ in \eqref{eq:lem1-I123} proves \eqref{eq:lem1-cgf}.

Finally, for \eqref{eq:lem1-tail}, suppose $(2\lambda)^{3}\beta\le\delta_{0}$. Since $\norm{\theta^{(i)}}_{\infty}\le\lambda$ and $\norm{2\theta-\theta^{(i)}}_{\infty}\le2\lambda$, Cauchy--Schwarz under $\Pp_{\theta^{(i)}}$, \eqref{eq:sec4-budget}, and \eqref{eq:lem1-cgf} yield
\begin{align*}
  \E_{\theta}e^{\abs{X_{i}}/(2\omega_{i})}
  &=\frac{Z(\theta^{(i)})}{Z(\theta)}\,
    \E_{\theta^{(i)}}\Biggl[e^{\abs{X_{i}}/(2\omega_{i})}
    \exp\Biggl(\sum_{j\in C_{i}}\theta_{j}X_{j}\Biggr)\Biggr]
  \le e^{3/(2e)}\frac{Z(\theta^{(i)})^{1/2}Z(2\theta-\theta^{(i)})^{1/2}}{Z(\theta)}\\
  &\le\exp\Biggl(C(1+\beta\lambda^{3})+\frac{1}{2}\Var\Biggl(\sum_{j\in C_{i}}\theta_{j}X_{j}\Biggr)\Biggr).
\end{align*}
By (LD1), Cauchy--Schwarz, and \eqref{eq:sec4-Ci-budget},
\[
  \Var\Biggl(\sum_{j\in C_{i}}\theta_{j}X_{j}\Biggr)
  =\sum_{j\in C_{i}}\sum_{k\in A_{j}\cap C_{i}}\theta_{j}\theta_{k}\E(X_{j}X_{k})
  \le C\lambda^{2}\sum_{j\in C_{i}}\omega_{j}\omega(A_{j})
  \le C\lambda^{2}\sqrt{\omega(C_{i})\beta}.
\]
Applying Markov's inequality to $e^{\abs{X_{i}}/(2\omega_{i})}$ proves \eqref{eq:lem1-tail}.
\end{proof}

For $U\subseteq[n]$, write $W_{U}:=\sum_{k\in U}X_{k}$. Given $t\ge0$ and the absolute constant $C_{0}\ge1$ specified in \Cref{lem:truncation} below, set
\begin{equation}\label{eq:sec4-GHL}
  L:=C_{0}\log(e+\beta^{-1}),\qquad
  G_{t}:=\bigl\{i\in[n]:(1+t)\omega(A_{i})\le L\bigr\}.
\end{equation}
Write $\Pp_{G_{t}}$, $\E_{G_{t}}$, and $\norm{\cdot}_{p,G_{t}}$ for $\Pp_{\theta}$, $\E_{\theta}$, and $\norm{\cdot}_{p,\theta}$ at $\theta=(t\1_{\{i\in G_{t}\}})_{i=1}^{n}$, and write $\Pp_{t}$ and $\E_{t}$ at $\theta=(t,\ldots,t)$. The second lemma controls the discarded large-neighborhood sum $W-W_{G_{t}}$ and records moment and tail estimates on $G_{t}$ under $\Pp_{G_{t}}$.

\begin{lemma}\label{lem:truncation}
Assume that $X_{1},\ldots,X_{n}$ are bounded and satisfy \eqref{eq:centering}, \textup{(LD1)}, \textup{(LD2)}, and \eqref{eq:cramer-condition}. There exist absolute constants $C_{0}\ge1$ and $c_{0},c_{1},q_{1},C>0$ such that whenever $\beta\le c_{0}$ and $0\le t\le c_{1}\beta^{-1/3}$,
\begin{align}
  \bigl|1-\Var(W_{G_{t}})\bigr|
  &\le\frac{C\beta(1+t)}{L},\qquad
  \E_{G_{t}}e^{\abs{W_{G_{t}}-t}}\le C,\label{eq:lem2-var-V}\\
  \Pp_{G_{t}}\bigl(\abs{W-W_{G_{t}}}>\beta(1+t)^{2}\bigr)
  &\le \beta^{2},\qquad
  \Pp_{t}\bigl(\abs{W-W_{G_{t}}}>\beta(1+t)^{2}\bigr)\le \beta^{2},\label{eq:lem2-WH}\\
  \norm{X_{i}}_{p,G_{t}}
  &\le C\omega_{i}(p+t)\qquad\text{for all }i\in G_{t}\text{ and }p\ge1,\label{eq:lem2-Lp}\\
  \Pp_{G_{t}}\Biggl(\sum_{k\in U}\abs{X_{k}}>CL\omega(U)\Biggr)
  &\le 2e^{-L}\qquad\text{for every nonempty }U\subseteq G_{t}.\label{eq:lem2-avg}
\end{align}
Moreover, if $0\le t\le\sqrt{\log(e+\beta^{-1})}$, then $\E_{G_{t}}e^{q_{1}\abs{X_{i}}/\omega_{i}}\le C$ for all $i\in G_{t}$.
\end{lemma}

\begin{proof}
Take $c_{0}\in(0,1/2]$ and $c_{1}>0$ small enough that $\beta\le c_{0}$ implies $\sqrt{\log(e+\beta^{-1})}\le c_{1}\beta^{-1/3}$, and that $\beta\le c_{0}$ and $0\le t\le c_{1}\beta^{-1/3}$ imply $8(1+t)^{3}\beta\le\delta_{0}$, where $\delta_{0}$ is as in \Cref{lem:tilted-cgf}. Since $(1+t)\omega(A_{i})>L$ for $i\notin G_{t}$, condition (LD1), $\Var(W)=1$, and \eqref{eq:sec4-Ci-budget} give
\begin{align*}
  \bigl|1-\Var(W_{G_{t}})\bigr|
  &=\Biggl|\sum_{i=1}^{n}\sum_{j\in A_{i}}
    \bigl(1-\1_{\{i\in G_{t},\,j\in G_{t}\}}\bigr)\E(X_{i}X_{j})\Biggr|
   \le 2\sum_{i\notin G_{t}}\sum_{j\in A_{i}}\abs{\E(X_{i}X_{j})}\\
  &\le C\sum_{i\notin G_{t}}\omega_{i}\omega(A_{i})
   \le\frac{C\beta(1+t)}{L}.
\end{align*}
Applying \eqref{eq:lem1-cgf} at $\theta=(s\1_{\{i\in G_{t}\}})_{i=1}^{n}$ for $s\in\{t,t+1,t-1\}$ and using $t\abs{1-\Var(W_{G_{t}})}\le C\beta t(1+t)/L\le C$ gives
\begin{align*}
  \E_{G_{t}}e^{\abs{W_{G_{t}}-t}}
  &\le e^{-t}\frac{\E e^{(t+1)W_{G_{t}}}}{\E e^{tW_{G_{t}}}}
      +e^{t}\frac{\E e^{(t-1)W_{G_{t}}}}{\E e^{tW_{G_{t}}}}\\
  &\le 2\exp\Bigl(t\bigl|\Var(W_{G_{t}})-1\bigr|+\frac{1}{2}\Var(W_{G_{t}})+C\beta(1+t)^{3}\Bigr)
   \le C,
\end{align*}
proving \eqref{eq:lem2-var-V}.

For \eqref{eq:lem2-WH}, the case $G_{t}=[n]$ is immediate since $W-W_{G_{t}}=0$. When $G_{t}\ne[n]$, set $\mu_{t}:=\sum_{i\notin G_{t}}\omega_{i}\bigl(1+d_{0}(1+t)\omega(C_{i})\bigr)$. Since $1<(1+t)\omega(A_{i})/L$ for $i\notin G_{t}$ and $\omega(C_{i})\le\omega(A_{i})$, \eqref{eq:sec4-Ci-budget} gives
\[
  \mu_{t}
  \le\frac{(1+d_{0})(1+t)^{2}}{L}\sum_{i\notin G_{t}}\omega_{i}\omega(A_{i})^{2}
  \le\frac{C_{*}\beta(1+t)^{2}}{L}
\]
for an absolute constant $C_{*}>0$ independent of $C_{0}$. For both $\theta=(t\1_{\{i\in G_{t}\}})_{i=1}^{n}$ and $\theta=(t,\ldots,t)$, Jensen's inequality and \eqref{eq:lem1-subexp} give $\E_{\theta}e^{q_{0}\abs{W-W_{G_{t}}}/\mu_{t}}\le2$. Choosing $C_{0}:=\max\{4,3C_{*}/q_{0}\}$ in \eqref{eq:sec4-GHL}, Markov's inequality yields
\[
  \Pp_{\theta}\bigl(\abs{W-W_{G_{t}}}>\beta(1+t)^{2}\bigr)
  \le 2e^{-q_{0}\beta(1+t)^{2}/\mu_{t}}
  \le 2e^{-q_{0}L/C_{*}}
  \le 2(e+\beta^{-1})^{-3}
  \le \beta^{2},
\]
which gives \eqref{eq:lem2-WH}.

For $i\in G_{t}$, we have $(1+t)\omega(C_{i})\le(1+t)\omega(A_{i})\le L$, while $\beta(1+t)^{3}\le C$ and $\beta(1+t)L\le C\beta^{2/3}\log(e+\beta^{-1})\le C$. Thus
\[
  (1+t)^{2}\sqrt{\omega(C_{i})\beta}
  =\sqrt{\beta(1+t)^{3}\cdot(1+t)\omega(C_{i})}
  \le\sqrt{\beta(1+t)^{3}L}
  \le C\min\bigl\{1+t,\,\sqrt{L}\bigr\}.
\]
Consequently, \eqref{eq:lem1-tail} gives an absolute constant $C_{2}>0$ such that for all $i\in G_{t}$ and $u\ge0$,
\begin{equation}\label{eq:lem2-G-tail}
  \Pp_{G_{t}}\Bigl(\frac{\abs{X_{i}}}{\omega_{i}}
  >C_{2}\bigl(1+\min\{1+t,\sqrt{L}\}\bigr)+u\Bigr)
  \le e^{-u/2}.
\end{equation}
Applying Minkowski's inequality and integrating $pu^{p-1}$ against \eqref{eq:lem2-G-tail} proves \eqref{eq:lem2-Lp}. When $0\le t\le\sqrt{\log(e+\beta^{-1})}$, we further have $\beta(1+t)^{3}L\le C\beta\log^{5/2}(e+\beta^{-1})\le C$, so \eqref{eq:lem1-tail} gives $\Pp_{G_{t}}(\abs{X_{i}}/\omega_{i}>C'_{2}+u)\le e^{-u/2}$ and hence $\E_{G_{t}}e^{\abs{X_{i}}/(4\omega_{i})}\le C$. Finally, put $\tau_{L}:=2C_{2}\sqrt{L}\ge C_{2}(1+\sqrt{L})$. By \eqref{eq:lem2-G-tail}, $\E_{G_{t}}\exp\bigl(\frac{1}{4}(\abs{X_{k}}/\omega_{k}-\tau_{L})_{+}\bigr)\le2$ for every $k\in G_{t}$. For any nonempty $U\subseteq G_{t}$, Jensen's inequality with weights $\omega_{k}/\omega(U)$ gives
\[
  \E_{G_{t}}\exp\Biggl(\frac{1}{4\omega(U)}\sum_{k\in U}\bigl(\abs{X_{k}}-\tau_{L}\omega_{k}\bigr)_{+}\Biggr)
  \le\sum_{k\in U}\frac{\omega_{k}}{\omega(U)}\,
     \E_{G_{t}}\exp\biggl(\frac{1}{4}\Bigl(\frac{\abs{X_{k}}}{\omega_{k}}-\tau_{L}\Bigr)_{+}\biggr)
  \le 2,
\]
and since $\tau_{L}\le 2C_{2}L$, Markov's inequality yields
\[
  \Pp_{G_{t}}\Biggl(\sum_{k\in U}\abs{X_{k}}>(2C_{2}+4)L\omega(U)\Biggr)
  \le\Pp_{G_{t}}\Biggl(\sum_{k\in U}\bigl(\abs{X_{k}}-\tau_{L}\omega_{k}\bigr)_{+}>4L\omega(U)\Biggr)
  \le 2e^{-L},
\]
which proves \eqref{eq:lem2-avg}.
\end{proof}

For $i,j\in[n]$, write $Z_{ij}:=X_{i}X_{j}-\E(X_{i}X_{j})$. The third lemma bounds the second moment under $\Pp_{G_{t}}$ of sums of centered products over pairs with small second neighborhoods.

\begin{lemma}\label{lem:pair-l2}
Under the assumptions of \Cref{lem:truncation}, there exist absolute constants $\eta_{*},C>0$ with the following property. Whenever $\beta\le c_{0}$, $0\le t\le\sqrt{\log(e+\beta^{-1})}$, and $K>0$ satisfies $tK\beta\le\eta_{*}$, every subset $\mathcal P\subseteq\bigl\{(i,j):i\in G_{t},\,j\in A_{i}\cap G_{t},\,\omega(A_{ij})\le K\beta\bigr\}$ satisfies
\begin{equation}\label{eq:lem3-pair}
  \Biggl\lVert\sum_{(i,j)\in\mathcal P}Z_{ij}\Biggr\rVert_{2,G_{t}}
  \le C\bigl(\sqrt{K}+t\bigr)\beta.
\end{equation}
\end{lemma}

\begin{proof}
Put $\eta_{*}:=q_{1}/12$, where $q_{1}$ is as in \Cref{lem:truncation}, so that $\E_{G_{t}}e^{q_{1}\abs{X_{a}}/\omega_{a}}\le C$ for every $a\in G_{t}$. Hence $\norm{W_{U\cap G_{t}}}_{s,G_{t}}\le C_{s}\omega(U)$ for every $U\subseteq[n]$ and $s\ge1$. Whenever $\omega(U)\le K\beta$ with $tK\beta\le\eta_{*}$, Jensen's inequality gives $\E_{G_{t}}e^{12t\abs{W_{U\cap G_{t}}}}\le C$, and H\"older's inequality together with $\abs{1-e^{-x}}\le\abs{x}e^{\abs{x}}$ yields, for all $a\in G_{t}$ and $(i,j)\in\mathcal P$,
\begin{equation}\label{eq:lem3-shift}
  \bigl\lVert X_{a}(1-e^{-tW_{U\cap G_{t}}})\bigr\rVert_{4,G_{t}}\le Ct\omega_{a}\omega(U),\qquad
  \bigl\lVert Z_{ij}(1-e^{-tW_{U\cap G_{t}}})\bigr\rVert_{2,G_{t}}\le Ct\omega_{i}\omega_{j}\omega(U).
\end{equation}

Set $U_{*}:=\max_{\mathcal T\subseteq\mathcal P}\norm{\sum_{(i,j)\in\mathcal T}Z_{ij}}_{2,G_{t}}$ and fix $\mathcal T\subseteq\mathcal P$ attaining $U_{*}$. Decompose
\begin{align}
  U_{*}^{2}
  &=\sum_{(i,j)\in\mathcal T}\sum_{(k,l)\in\mathcal T}\E_{G_{t}}[Z_{ij}Z_{kl}]\notag\\
  &=\sum_{(i,j)\in\mathcal T}
    \sum_{\substack{(k,l)\in\mathcal T\\ \{k,l\}\cap A_{ij}=\varnothing}}
    \E_{G_{t}}[Z_{ij}Z_{kl}]
    +\sum_{(k,l)\in\mathcal T}
     \sum_{\substack{(i,j)\in\mathcal T\\ \{i,j\}\cap A_{kl}=\varnothing,\,
      \{k,l\}\cap A_{ij}\ne\varnothing}}
     \E_{G_{t}}[Z_{kl}Z_{ij}]\notag\\
  &\quad+\sum_{(i,j)\in\mathcal T}
    \sum_{\substack{(k,l)\in\mathcal T\\ \{k,l\}\cap A_{ij}\ne\varnothing,\,
      \{i,j\}\cap A_{kl}\ne\varnothing}}
    \E_{G_{t}}[Z_{ij}Z_{kl}]
  =:J_{1}+J_{2}+J_{3}.\label{eq:lem3-J123}
\end{align}
For $J_{1}$, for each $(i,j)\in\mathcal T$, condition (LD2) implies $\E_{G_{t}}\bigl[Z_{ij}e^{-tW_{A_{ij}\cap G_{t}}}\sum_{(k,l)\in\mathcal T:\,\{k,l\}\cap A_{ij}=\varnothing}Z_{kl}\bigr]=0$. By Cauchy--Schwarz, \eqref{eq:lem3-shift} with $U=A_{ij}$, the definition of $U_{*}$, and \eqref{eq:sec4-Ci-budget},
\[
  \abs{J_{1}}
  =\Biggl|\sum_{(i,j)\in\mathcal T}\E_{G_{t}}\biggl[
    Z_{ij}\bigl(1-e^{-tW_{A_{ij}\cap G_{t}}}\bigr)
    \sum_{\substack{(k,l)\in\mathcal T\\ \{k,l\}\cap A_{ij}=\varnothing}}Z_{kl}
   \biggr]\Biggr|
  \le\sum_{(i,j)\in\mathcal T}Ct\omega_{i}\omega_{j}\omega(A_{ij})U_{*}
  \le Ct\beta U_{*}.
\]
For $J_{2}$, for each fixed $(k,l)\in\mathcal T$, every pair $(i,j)$ in the inner sum satisfies $\{i,j\}\cap A_{kl}=\varnothing$, so (LD2) again gives $\E_{G_{t}}\bigl[Z_{kl}e^{-tW_{A_{kl}\cap G_{t}}}\sum_{(i,j)\in\mathcal T:\,\{i,j\}\cap A_{kl}=\varnothing,\,\{k,l\}\cap A_{ij}\ne\varnothing}Z_{ij}\bigr]=0$, and the same estimate yields $\abs{J_{2}}\le Ct\beta U_{*}$.

For $J_{3}$, set $m_{ij,kl}:=(\1_{\{k\in A_{ij}\}}+\1_{\{l\in A_{ij}\}})(\1_{\{i\in A_{kl}\}}+\1_{\{j\in A_{kl}\}})$, and for $b,d\in[n]$ define
\begin{align*}
  L_{b,d}&:=\sum_{\substack{a\in G_{t}:\,(b,a)\in\mathcal T\\ d\in A_{ba}}}X_{a}
           +\sum_{\substack{a\in G_{t}:\,(a,b)\in\mathcal T\\ d\in A_{ab}}}X_{a},\\
  T_{b,d}&:=X_{b}L_{b,d}-\E[X_{b}L_{b,d}]
           =\sum_{(i,j)\in\mathcal T}\bigl(\1_{\{i=b\}}+\1_{\{j=b\}}\bigr)\1_{\{d\in A_{ij}\}}Z_{ij}.
\end{align*}
Note that $\sum_{b=1}^{n}\sum_{d=1}^{n}T_{b,d}T_{d,b}=\sum_{(i,j)\in\mathcal T}\sum_{(k,l)\in\mathcal T}m_{ij,kl}Z_{ij}Z_{kl}$ and
\[
  \bigl|\1_{\{\{k,l\}\cap A_{ij}\ne\varnothing,\,\{i,j\}\cap A_{kl}\ne\varnothing\}}-m_{ij,kl}\bigr|
  \le 3\bigl(\1_{\{k,l\in A_{ij}\}}+\1_{\{i,j\in A_{kl}\}}\bigr).
\]
Consequently,
\begin{align}
  \abs{J_{3}}
  &\le 3\sum_{(i,j)\in\mathcal T}\sum_{(k,l)\in\mathcal T}
       \bigl(\1_{\{k,l\in A_{ij}\}}+\1_{\{i,j\in A_{kl}\}}\bigr)\bigl|\E_{G_{t}}[Z_{ij}Z_{kl}]\bigr|
      +\sum_{b=1}^{n}\sum_{d=1}^{n}\norm{T_{b,d}}_{2,G_{t}}\norm{T_{d,b}}_{2,G_{t}}\notag\\
  &=:J_{31}+J_{32}.\label{eq:lem3-J31-32}
\end{align}
For $J_{31}$, since $\abs{\E_{G_{t}}[Z_{ij}Z_{kl}]}\le C\omega_{i}\omega_{j}\omega_{k}\omega_{l}$ and $\omega(A_{ij})\le K\beta$ for $(i,j)\in\mathcal T$, symmetry and \eqref{eq:sec4-Ci-budget} give
\[
  J_{31}
  \le C\sum_{(i,j)\in\mathcal T}\omega_{i}\omega_{j}
      \sum_{k\in A_{ij}}\sum_{l\in A_{ij}}\omega_{k}\omega_{l}
  =C\sum_{(i,j)\in\mathcal T}\omega_{i}\omega_{j}\omega(A_{ij})^{2}
  \le CK\beta^{2}.
\]
For $J_{32}$, we first bound linear forms $L_{J}:=\sum_{a\in J}u_{a}X_{a}$ for any $I\subseteq G_{t}$ with $\omega(C_{a})\le K\beta$ for all $a\in I$, deterministic coefficients $\abs{u_{a}}\le2$, and $S_{I}:=\sum_{a\in I}\omega_{a}\omega(C_{a})$. Put $M_{4}:=\max_{J\subseteq I}\norm{L_{J}}_{4,G_{t}}$ and choose $J\subseteq I$ attaining $M_{4}$. Since $\E_{G_{t}}\bigl[X_{a}e^{-tW_{C_{a}\cap G_{t}}}L_{J\setminus C_{a}}^{3}\bigr]=0$ for $a\in J$, using $\abs{x^{3}-y^{3}}\le2\abs{x-y}(x^{2}+y^{2})$, H\"older's inequality, $\norm{L_{J}-L_{J\setminus C_{a}}}_{4,G_{t}}\le C\omega(C_{a})$, and \eqref{eq:lem3-shift} with $U=C_{a}$ gives
\begin{align*}
  M_{4}^{4}
  &=\sum_{a\in J}u_{a}\E_{G_{t}}\bigl[X_{a}\bigl(L_{J}^{3}-e^{-tW_{C_{a}\cap G_{t}}}L_{J\setminus C_{a}}^{3}\bigr)\bigr]\\
  &\le 2\sum_{a\in J}\E_{G_{t}}\bigl[\abs{X_{a}}\,\abs{L_{J}^{3}-L_{J\setminus C_{a}}^{3}}\bigr]
      +2\sum_{a\in J}\E_{G_{t}}\bigl[\abs{X_{a}(1-e^{-tW_{C_{a}\cap G_{t}}})}\,\abs{L_{J\setminus C_{a}}}^{3}\bigr]\\
  &\le CM_{4}^{2}S_{I}+CtM_{4}^{3}S_{I},
\end{align*}
so $M_{4}\le C(\sqrt{S_{I}}+tS_{I})$, and taking $t=0$ under $\Pp$ likewise gives $\max_{J\subseteq I}\norm{L_{J}}_{4}\le C\sqrt{S_{I}}$. For fixed $b,d\in[n]$, every $a$ appearing in $L_{b,d}$ satisfies $\omega(C_{a})\le\omega(A_{ba})\le K\beta$ when $(b,a)\in\mathcal T$ and $\omega(C_{a})\le\omega(A_{a})\le\omega(A_{ab})\le K\beta$ when $(a,b)\in\mathcal T$. Hence, with
\begin{align*}
  S_{b,d}&:=\sum_{a\in G_{t}}\bigl(\1_{\{(b,a)\in\mathcal T,\,d\in A_{ba}\}}
            +\1_{\{(a,b)\in\mathcal T,\,d\in A_{ab}\}}\bigr)\omega_{a}\omega(C_{a}),\\
  \bar S_{b}&:=\sum_{a\in G_{t}}\bigl(\1_{\{(b,a)\in\mathcal T\}}
            +\1_{\{(a,b)\in\mathcal T\}}\bigr)\omega_{a}\omega(C_{a}),
\end{align*}
H\"older's inequality gives
\[
  \norm{T_{b,d}}_{2,G_{t}}
  \le\norm{X_{b}}_{4,G_{t}}\norm{L_{b,d}}_{4,G_{t}}+\norm{X_{b}}_{4}\norm{L_{b,d}}_{4}
  \le C\omega_{b}\bigl(\sqrt{S_{b,d}}+tS_{b,d}\bigr).
\]
Moreover, $S_{b,d}\le\bar S_{b}$, $\sum_{b=1}^{n}\omega_{b}\bar S_{b}\le 2\sum_{(i,j)\in\mathcal T}\omega_{i}\omega_{j}\omega(A_{ij})\le 2\beta$, and
\[
  \sum_{b=1}^{n}\sum_{d=1}^{n}\omega_{b}\omega_{d}S_{b,d}
  =\sum_{(i,j)\in\mathcal T}\omega_{i}\omega_{j}\omega(A_{ij})\bigl(\omega(C_{j})+\omega(C_{i})\bigr)
  \le 2K\beta^{2},
\]
so $\sum_{b,d=1}^{n}\omega_{b}\omega_{d}S_{b,d}S_{d,b}\le(\sum_{b=1}^{n}\omega_{b}\bar S_{b})^{2}\le 4\beta^{2}$. By the arithmetic--geometric mean and Cauchy--Schwarz inequalities,
\begin{align*}
  J_{32}
  &\le C\sum_{b,d=1}^{n}\omega_{b}\omega_{d}\sqrt{S_{b,d}S_{d,b}}
      +Ct\sum_{b,d=1}^{n}\omega_{b}\omega_{d}S_{b,d}\sqrt{S_{d,b}}
      +Ct^{2}\sum_{b,d=1}^{n}\omega_{b}\omega_{d}S_{b,d}S_{d,b}\\
  &\le C\sum_{b,d=1}^{n}\omega_{b}\omega_{d}S_{b,d}
      +Ct\Biggl(\sum_{b,d=1}^{n}\omega_{b}\omega_{d}S_{b,d}\Biggr)^{1/2}
         \Biggl(\sum_{b,d=1}^{n}\omega_{b}\omega_{d}S_{b,d}S_{d,b}\Biggr)^{1/2}
      +Ct^{2}\beta^{2}
  \le C(K+t^{2})\beta^{2}.
\end{align*}
Combining $J_{1},J_{2},J_{31},J_{32}$ in \eqref{eq:lem3-J123}--\eqref{eq:lem3-J31-32} gives $U_{*}^{2}\le Ct\beta U_{*}+C(K+t^{2})\beta^{2}$, whence $U_{*}\le C(\sqrt{K}+t)\beta$.
\end{proof}

The fourth lemma bounds interval probabilities for $W_{G_{t}}-t$ under $\Pp_{G_{t}}$ weighted by a fifth marginal moment.

\begin{lemma}\label{lem:weighted-interval}
Under the assumptions of \Cref{lem:truncation}, after shrinking $c_{0}>0$ if necessary, there exists an absolute constant $C>0$ with the following property. Whenever $\beta\le c_{0}$ and $0\le t\le\sqrt{\log(e+\beta^{-1})}$, there exist deterministic weights $(e_{k})_{k=1}^{n}$ satisfying $0\le e_{k}\le\omega(C_{k})\1_{\{k\in G_{t}\}}$ and $\sum_{k=1}^{n}\omega_{k}e_{k}\le C\beta^{2}$ such that, for every $k\in G_{t}$ and every bounded interval $I\subset\R$,
\begin{equation}\label{eq:lem4-interval}
  \E_{G_{t}}\biggl[\Bigl(1+\frac{\abs{X_{k}}^{5}}{\omega_{k}^{5}}\Bigr)\1_{\{W_{G_{t}}-t\in I\}}\biggr]
  \le C(1+t)\bigl(\abs{I}+\beta+e_{k}\bigr).
\end{equation}
\end{lemma}

\begin{proof}
Set $\rho:=1/80$, and choose absolute constants $K\ge1$, $\eta_{0}>0$, $K_{*}\ge1$, and $\Lambda\ge1$ in this order as specified below. Put
\[
  J_{0}:=\bigl\{i\in G_{t}:\omega(A_{i})\le K\beta\bigr\},\quad
  E:=\biggl\{k\in G_{t}:\sum_{\substack{i\in J_{0}\\ k\in A_{i}}}\omega_{i}\omega(A_{i})>\eta_{0}\biggr\},\quad
  e_{k}:=\omega(C_{k})\1_{\{k\in E\}}.
\]
By \eqref{eq:sec4-Ci-budget},
\begin{equation}\label{eq:lem4-ek-sum}
  \sum_{k=1}^{n}\omega_{k}e_{k}
  \le\frac{1}{\eta_{0}}\sum_{i\in J_{0}}\omega_{i}\omega(A_{i})\sum_{k\in A_{i}}\omega_{k}\omega(C_{k})
  \le\frac{K\beta}{\eta_{0}}\sum_{i=1}^{n}\sum_{k\in A_{i}}\omega_{i}\omega_{k}\omega(C_{k})
  \le\frac{K}{\eta_{0}}\beta^{2}.
\end{equation}
Throughout this proof, $p$ ranges over the nonnegative integers.
By \Cref{lem:truncation} and \eqref{eq:sec4-budget}, choosing an absolute constant $C_{2}>0$ sufficiently large ensures that $Z_{p,k}:=\abs{X_{k}}^{p}/(C_{2}^{p}p!\,\omega_{k}^{p})$ for $p\ge0$, with $Z_{0,k}:=1$, satisfies $\norm{Z_{p,k}}_{4,G_{t}}\le\rho^{p}$ and $\E Z_{p,k}\le\rho^{p}$ for all $k\in G_{t}$ and $p\ge0$. Set
\[
  h_{p}:=\Lambda(p+2)^{4}\beta,\qquad
  h_{p,k}:=h_{p}\Bigl(1+\1_{\{p\ge1\}}\frac{e_{k}}{\beta}\Bigr)\qquad(p\ge0,\,k\in G_{t}).
\]
Let $I$ range over all bounded closed intervals, and write $d:=\abs{I}\ge0$. It suffices to prove that
\[
  M:=\sup_{p\ge0,\,k\in G_{t},\,I}
     \frac{\E_{G_{t}}\bigl[Z_{p,k}\1_{\{W_{G_{t}}-t\in I\}}\bigr]}{(1+t)\bigl(\abs{I}+h_{p,k}\bigr)}
  \le \frac{1}{16\Lambda\beta}<\infty
\]
satisfies $M\le C+\frac{1}{4}M$, since taking $p=0$ and $p=5$ then gives \eqref{eq:lem4-interval}.

When $p\ge\log(\beta^{-1})/\log(1/\rho)$, we have $\E_{G_{t}}[Z_{p,k}\1_{\{W_{G_{t}}-t\in I\}}]\le\norm{Z_{p,k}}_{4,G_{t}}\le\rho^{p}\le \beta\le(1+t)(d+h_{p,k})$, so we assume $0\le p\le C_{3}\log(e+\beta^{-1})$ below. For any nonnegative integers $r_{1},\ldots,r_{s}$ summing to $m\ge1$ and sites $v_{1},\ldots,v_{s}\in G_{t}$, the identity
\[
  Z_{p,k}\prod_{a=1}^{s}\frac{\abs{X_{v_{a}}}^{r_{a}}}{\omega_{v_{a}}^{r_{a}}}
  =C_{2}^{m}\frac{(p+m)!}{p!}\,Z_{p+m,k}^{\frac{p}{p+m}}
   \prod_{a=1}^{s}Z_{p+m,v_{a}}^{\frac{r_{a}}{p+m}},
\]
H\"older's inequality, and the definition of $M$ give
\begin{equation}\label{eq:lem4-product}
  \E_{G_{t}}\Biggl[Z_{p,k}\prod_{a=1}^{s}\frac{\abs{X_{v_{a}}}^{r_{a}}}{\omega_{v_{a}}^{r_{a}}}
    \1_{\{W_{G_{t}}-t\in I\}}\Biggr]
  \le C_{2}^{m}(p+m)^{m}M(1+t)\bigl(d+h_{p+m,k}\bigr)^{\frac{p}{p+m}}
      \prod_{a=1}^{s}\bigl(d+h_{p+m,v_{a}}\bigr)^{\frac{r_{a}}{p+m}}.
\end{equation}
Moreover, for $r>0$ and $I_{r}:=I+[-r,r]$, writing
\begin{equation}\label{eq:lem4-kernel}
  K_{r,I}(v):=\bigl(1+\operatorname{dist}(v,I)/r\bigr)^{-2}
  =\int_{0}^{\infty}\frac{2}{(1+s)^{3}}\1_{I_{rs}}(v)\dd s
\end{equation}
and applying \eqref{eq:lem4-product} on $I_{rs}$ together with H\"older's inequality in $s$ replaces $\1_{\{W_{G_{t}}-t\in I\}}$ in \eqref{eq:lem4-product} by $K_{r,I}(W_{G_{t}}-t)$ and $d$ by $d+2r$.

\smallskip\noindent\emph{Case 1: $p=0$ or $k\notin E$.}
Here $h_{p,k}=h_{p}$. Put $J:=J_{0}$ if $p=0$, and $J:=\{i\in J_{0}:k\notin A_{i}\}$ if $p\ge1$ and $k\notin E$. By \eqref{eq:sec4-Ci-budget} and the definition of $E$,
\begin{equation}\label{eq:lem4-GminusJ}
  \sum_{i\in G_{t}\setminus J}\omega_{i}\omega(A_{i})
  =\sum_{\substack{i\in G_{t}\\ \omega(A_{i})>K\beta}}\omega_{i}\omega(A_{i})
   +\1_{\{p\ge1\}}\sum_{\substack{i\in J_{0}\\ k\in A_{i}}}\omega_{i}\omega(A_{i})
  \le\frac{1}{K}+\eta_{0}.
\end{equation}
Hence $\Var(W_{G_{t}}-W_{J})\le C\sum_{i\in G_{t}\setminus J}\omega_{i}\omega(A_{i})\le C$, so $\Var(W_{J})\le C$ and $\abs{\Cov(W_{G_{t}},W_{J})}\le C$ by \eqref{eq:lem2-var-V}. Applying \eqref{eq:lem1-cgf} to $tW_{G_{t}}\pm W_{J}$ and $tW_{G_{t}}$ gives $\E_{G_{t}}\exp\bigl(\pm\{W_{J}-t\Cov(W_{G_{t}},W_{J})\}\bigr)\le C$, whence $\norm{W_{J}}_{2,G_{t}}\le C(1+t)$.

Let $\varphi(v):=\min\bigl\{1,\max\{0,1-\operatorname{dist}(v,I)/h_{p}\}\bigr\}$ and $f(v):=\int_{-\infty}^{v}e^{-t(v-x)}\varphi(x)\dd x$, so that $\1_{I}\le\varphi\le\1_{I_{h_{p}}}$, $f'+tf=\varphi$, and $0\le f(v)\le d+h_{p}$. Set $K_{p}:=K_{*}(p+2)^{4}$, $\mathcal P_{s}:=\{(i,j):i\in J,\,j\in A_{i}\cap G_{t},\,\omega(A_{ij})\le K_{p}\beta\}$, and $\mathcal P_{l}:=\{(i,j):i\in J,\,j\in A_{i}\cap G_{t},\,\omega(A_{ij})>K_{p}\beta\}$. By \eqref{eq:sec4-Ci-budget}, $\sum_{(i,j)\in\mathcal P_{l}}\omega_{i}\omega_{j}\le K_{p}^{-1}\le(16K_{*})^{-1}$, so \eqref{eq:lem2-var-V} and \eqref{eq:lem4-GminusJ} give
\begin{align*}
  \sum_{(i,j)\in\mathcal P_{s}}\E(X_{i}X_{j})
  &=\Var(W_{G_{t}})-\sum_{i\in G_{t}\setminus J}\sum_{j\in A_{i}\cap G_{t}}\E(X_{i}X_{j})
    -\sum_{(i,j)\in\mathcal P_{l}}\E(X_{i}X_{j})\\
  &\ge 1-\frac{C\beta(1+t)}{L}-C\Bigl(\frac{1}{K}+\eta_{0}+\frac{1}{16K_{*}}\Bigr)
   \ge\frac{1}{2}
\end{align*}
for $K$ and $K_{*}$ chosen sufficiently large and $\eta_{0}$ and $c_{0}$ sufficiently small. For every $i\in J$, condition (LD1) gives $\E_{G_{t}}\bigl[Z_{p,k}X_{i}e^{-tW_{A_{i}\cap G_{t}}}f(W_{G_{t}\setminus A_{i}}-t)\bigr]=0$, so expanding
\[
  f(W_{G_{t}}-t)-e^{-tW_{A_{i}\cap G_{t}}}f(W_{G_{t}\setminus A_{i}}-t)
  =\int_{0}^{1}W_{A_{i}\cap G_{t}}e^{-tuW_{A_{i}\cap G_{t}}}\varphi(W_{G_{t}}-t-uW_{A_{i}\cap G_{t}})\dd u
\]
yields
\begin{align}
  &\frac{1}{2}\E_{G_{t}}\bigl[Z_{p,k}\1_{\{W_{G_{t}}-t\in I\}}\bigr]
   \le\Biggl(\sum_{(i,j)\in\mathcal P_{s}}\E(X_{i}X_{j})\Biggr)\E_{G_{t}}\bigl[Z_{p,k}\varphi(W_{G_{t}}-t)\bigr]\notag\\
  &\quad=\E_{G_{t}}\bigl[Z_{p,k}W_{J}f(W_{G_{t}}-t)\bigr]\notag\\
  &\qquad-\sum_{i\in J}\sum_{j\in A_{i}\cap G_{t}}\int_{0}^{1}
     \E_{G_{t}}\bigl[Z_{p,k}X_{i}X_{j}(e^{-tuW_{A_{i}\cap G_{t}}}-1)\varphi(W_{G_{t}}-t-uW_{A_{i}\cap G_{t}})\bigr]\dd u\notag\\
  &\qquad-\sum_{i\in J}\sum_{j\in A_{i}\cap G_{t}}\int_{0}^{1}
     \E_{G_{t}}\bigl[Z_{p,k}X_{i}X_{j}\bigl(\varphi(W_{G_{t}}-t-uW_{A_{i}\cap G_{t}})-\varphi(W_{G_{t}}-t)\bigr)\bigr]\dd u\notag\\
  &\qquad-\E_{G_{t}}\Biggl[Z_{p,k}\varphi(W_{G_{t}}-t)\sum_{(i,j)\in\mathcal P_{s}}Z_{ij}\Biggr]
     -\sum_{(i,j)\in\mathcal P_{l}}\E_{G_{t}}\bigl[Z_{p,k}X_{i}X_{j}\varphi(W_{G_{t}}-t)\bigr]\notag\\
  &\quad\le L_{1}+L_{2}+L_{3}+L_{4}+L_{5},\label{eq:lem4-L1-5}
\end{align}
where $L_{1},\ldots,L_{5}$ denote the absolute values of the five terms on the right-hand side.

For $L_{1}$, Cauchy--Schwarz gives $L_{1}\le\norm{f}_{\infty}\norm{Z_{p,k}}_{2,G_{t}}\norm{W_{J}}_{2,G_{t}}\le C(1+t)(d+h_{p})$.

For $L_{2}$, since $\omega(A_{i})\le K\beta$ for $i\in J$ and $tK\beta\le\eta_{*}$ for $\beta\le c_{0}$ small, H\"older's inequality and \eqref{eq:sec4-Ci-budget} give $L_{2}\le Ct\sum_{i\in J}\sum_{j\in A_{i}\cap G_{t}}\omega_{i}\omega_{j}\omega(A_{i})\le Ct\beta\le C(1+t)(d+h_{p})$.

For $L_{3}$, note that $\abs{\varphi(v-y)-\varphi(v)}\le 16(\abs{y}/h_{p}+\abs{y}^{2}/h_{p}^{2})K_{h_{p},I}(v)$ and $\abs{W_{A_{i}\cap G_{t}}}^{q}\le\omega(A_{i})^{q-1}\sum_{l\in A_{i}\cap G_{t}}\omega_{l}\abs{X_{l}}^{q}/\omega_{l}^{q}$ for $q\in\{1,2\}$. Since $e_{k}=0$ whenever $p\ge1$ in Case~1, $e_{i}\le\omega(A_{i})\le K\beta$ for $i\in J$, $h_{p+q+2}\le 81h_{p}$, and $(1+e_{j}/\beta)^{1/(p+q+2)}(1+e_{l}/\beta)^{q/(p+q+2)}\le 1+\omega(C_{j})/\beta+\omega(C_{l})/\beta$, the kernel version of \eqref{eq:lem4-product} with $m=q+2$ and \eqref{eq:sec4-Ci-budget} yield
\begin{align*}
  L_{3}
  &\le 16\sum_{q=1}^{2}\frac{1}{h_{p}^{q}}
       \sum_{i\in J}\sum_{j\in A_{i}\cap G_{t}}\sum_{l\in A_{i}\cap G_{t}}
       \omega_{i}\omega_{j}\omega_{l}\omega(A_{i})^{q-1}
       \E_{G_{t}}\biggl[Z_{p,k}\frac{\abs{X_{i}}}{\omega_{i}}\frac{\abs{X_{j}}}{\omega_{j}}
         \frac{\abs{X_{l}}^{q}}{\omega_{l}^{q}}K_{h_{p},I}(W_{G_{t}}-t)\biggr]\\
  &\le C_{K}(p+4)^{4}M(1+t)(d+h_{p})
       \sum_{q=1}^{2}\frac{1}{h_{p}^{q}}
       \sum_{i\in J}\sum_{j\in A_{i}\cap G_{t}}\sum_{l\in A_{i}\cap G_{t}}
       \omega_{i}\omega_{j}\omega_{l}\omega(A_{i})^{q-1}
       \Bigl(1+\frac{\omega(C_{j})}{\beta}+\frac{\omega(C_{l})}{\beta}\Bigr)\\
  &\le C'_{K}(p+4)^{4}M(1+t)(d+h_{p})\frac{\beta}{h_{p}}\Bigl(1+\frac{K\beta}{h_{p}}\Bigr)
  \le\frac{1}{16}M(1+t)(d+h_{p})
\end{align*}
for $\Lambda$ sufficiently large.

For $L_{4}$, since $0\le p\le C_{3}\log(e+\beta^{-1})$ and $0\le t\le\sqrt{\log(e+\beta^{-1})}$ imply $tK_{p}\beta\le\eta_{*}$ for $\beta\le c_{0}$ small, Cauchy--Schwarz and \Cref{lem:pair-l2} give $L_{4}\le C(\sqrt{K_{p}}+t)\beta\le C_{K_{*}}(1+t)(d+h_{p})$.

For $L_{5}$, since $I_{h_{p}}$ has length $d+2h_{p}$, applying \eqref{eq:lem4-product} on $I_{h_{p}}$ with $m=2$ and then H\"older's inequality with $u:=1/(p+2)$ along with $\sum_{(i,j)\in\mathcal P_{l}}\omega_{i}\omega_{j}\le K_{p}^{-1}$ and $\sum_{(i,j)\in\mathcal P_{l}}\omega_{i}\omega_{j}\omega(C_{j})\le \beta$, we obtain
\begin{align*}
  L_{5}
  &\le C_{K}(p+2)^{2}M(1+t)(d+h_{p})
       \sum_{(i,j)\in\mathcal P_{l}}\omega_{i}\omega_{j}\Bigl(1+\frac{\omega(C_{j})}{\beta}\Bigr)^{u}\\
  &\le C_{K}(p+2)^{2}M(1+t)(d+h_{p})
       \Biggl(\sum_{(i,j)\in\mathcal P_{l}}\omega_{i}\omega_{j}\Biggr)^{1-u}
       \Biggl(\sum_{(i,j)\in\mathcal P_{l}}\omega_{i}\omega_{j}\Bigl(1+\frac{\omega(C_{j})}{\beta}\Bigr)\Biggr)^{u}\\
  &\le C'_{K}(p+2)^{2}K_{p}^{-1+u}M(1+t)(d+h_{p})
  \le C'_{K}K_{*}^{-1/2}M(1+t)(d+h_{p})
  \le\frac{1}{16}M(1+t)(d+h_{p})
\end{align*}
for $K_{*}$ chosen sufficiently large after $K$. Substituting the bounds for $L_{1},\ldots,L_{5}$ into \eqref{eq:lem4-L1-5} gives $\E_{G_{t}}[Z_{p,k}\1_{\{W_{G_{t}}-t\in I\}}]\le(C+\frac{1}{4}M)(1+t)(d+h_{p,k})$.

\smallskip\noindent\emph{Case 2: $p\ge1$ and $k\in E$.}
Here $h_{p,k}=h_{p}\bigl(1+\omega(C_{k})/\beta\bigr)=\Lambda(p+2)^{4}\bigl(\beta+\omega(C_{k})\bigr)$. If $t\omega(C_{k})>\eta_{*}$, then $(1+t)(d+h_{p,k})\ge th_{p,k}\ge\eta_{*}$ while $\E_{G_{t}}[Z_{p,k}\1_{\{W_{G_{t}}-t\in I\}}]\le1$, giving the bound $1/\eta_{*}$. Suppose now that $t\omega(C_{k})\le\eta_{*}$. Note that $\{W_{G_{t}\setminus C_{k}}-t\in I_{h_{p,k}}\}\subseteq\{W_{G_{t}}-t\in I_{2h_{p,k}}\}\cup\{\operatorname{dist}(W_{G_{t}}-t,I)\le h_{p,k}+\abs{W_{C_{k}\cap G_{t}}},\,\abs{W_{C_{k}\cap G_{t}}}>h_{p,k}\}$, and on the latter event we have $1\le 9(W_{C_{k}\cap G_{t}}/h_{p,k})^{2}K_{h_{p,k},I}(W_{G_{t}}-t)$. Combining this with $\{W_{G_{t}}-t\in I\}\subseteq\{W_{G_{t}\setminus C_{k}}-t\in I_{h_{p,k}}\}\cup\{W_{G_{t}}-t\in I,\,\abs{W_{C_{k}\cap G_{t}}}>h_{p,k}\}$ and the independence of $X_{k}$ from $(X_{j})_{j\notin C_{k}}$ after inserting $e^{-tW_{C_{k}\cap G_{t}}}$, we obtain
\begin{align}
  \E_{G_{t}}\bigl[Z_{p,k}\1_{\{W_{G_{t}}-t\in I\}}\bigr]
  &\le\E_{G_{t}}\bigl[Z_{p,k}\1_{\{W_{G_{t}\setminus C_{k}}-t\in I_{h_{p,k}}\}}\bigr]
     +\E_{G_{t}}\biggl[Z_{p,k}\frac{W_{C_{k}\cap G_{t}}^{2}}{h_{p,k}^{2}}\1_{\{W_{G_{t}}-t\in I\}}\biggr]\notag\\
  &\le(\E Z_{p,k})\Pp_{G_{t}}\bigl(W_{G_{t}\setminus C_{k}}-t\in I_{h_{p,k}}\bigr)
     +\E_{G_{t}}\bigl[(Z_{p,k}+1)\abs{1-e^{-tW_{C_{k}\cap G_{t}}}}\bigr]\notag\\
  &\quad+\E_{G_{t}}\biggl[Z_{p,k}\frac{W_{C_{k}\cap G_{t}}^{2}}{h_{p,k}^{2}}\1_{\{W_{G_{t}}-t\in I\}}\biggr]\notag\\
  &\le\rho\Pp_{G_{t}}\bigl(W_{G_{t}}-t\in I_{2h_{p,k}}\bigr)
     +\E_{G_{t}}\bigl[(Z_{p,k}+1)\abs{1-e^{-tW_{C_{k}\cap G_{t}}}}\bigr]\notag\\
  &\quad+9\E_{G_{t}}\biggl[\frac{W_{C_{k}\cap G_{t}}^{2}}{h_{p,k}^{2}}K_{h_{p,k},I}(W_{G_{t}}-t)\biggr]
     +\E_{G_{t}}\biggl[Z_{p,k}\frac{W_{C_{k}\cap G_{t}}^{2}}{h_{p,k}^{2}}\1_{\{W_{G_{t}}-t\in I\}}\biggr]\notag\\
  &=:Q_{1}+Q_{2}+Q_{3}+Q_{4}.\label{eq:lem4-Q1-4}
\end{align}
For $Q_{1}$, since $\abs{I_{2h_{p,k}}}=d+4h_{p,k}$, $h_{0}\le h_{p,k}$, and $\rho=1/80$, the definition of $M$ gives $Q_{1}\le\rho M(1+t)(d+4h_{p,k}+h_{0})\le\frac{1}{16}M(1+t)(d+h_{p,k})$.

For $Q_{2}$, since $t\omega(C_{k})\le\eta_{*}$, H\"older's inequality gives $Q_{2}\le Ct\omega(C_{k})\le C(1+t)(d+h_{p,k})$.

For $Q_{3}$ and $Q_{4}$, Cauchy--Schwarz gives $W_{C_{k}\cap G_{t}}^{2}\le\omega(C_{k})\sum_{j\in C_{k}\cap G_{t}}\omega_{j}X_{j}^{2}/\omega_{j}^{2}$. Applying \eqref{eq:lem4-product} with $m=2$, together with its kernel version at $p=0$ for $Q_{3}$, and using $h_{p+2,k}\le 16h_{p,k}$, $h_{p+2}\le 16h_{p}$, $h_{2}\le 81h_{p}$, $(A+B')^{2/(p+2)}A^{p/(p+2)}\le A+B'$ for $A>0$ and $B'\ge0$, and \eqref{eq:lem4-ek-sum}, we obtain
\begin{align*}
  Q_{3}+Q_{4}
  &\le C(p+2)^{2}M(1+t)\frac{\omega(C_{k})}{h_{p,k}^{2}}
       \sum_{j\in C_{k}\cap G_{t}}\omega_{j}\Bigl(d+h_{p,k}+\frac{h_{p}e_{j}}{\beta}\Bigr)\\
  &\le C_{K,\eta_{0}}(p+2)^{2}M(1+t)(d+h_{p,k})
       \biggl(\frac{\omega(C_{k})^{2}}{h_{p,k}^{2}}+\frac{\omega(C_{k})h_{p}\beta}{h_{p,k}^{3}}\biggr)\\
  &\le\frac{C'_{K,\eta_{0}}}{\Lambda^{2}}M(1+t)(d+h_{p,k})
  \le\frac{1}{16}M(1+t)(d+h_{p,k})
\end{align*}
for $\Lambda$ sufficiently large, since $\omega(C_{k})\beta^{2}\le\bigl(\beta+\omega(C_{k})\bigr)^{3}$. Combining $Q_{1},\ldots,Q_{4}$ in \eqref{eq:lem4-Q1-4} and taking the supremum over $p,k,I$ yields $M\le C+\frac{1}{4}M$, completing the proof.
\end{proof}

We are now ready to prove \Cref{thm:main}.
\begin{proof}[Proof of \Cref{thm:main}]
Choose an absolute constant $c_{0}\in(0,1/2]$ small enough for \Cref{lem:truncation,lem:pair-l2,lem:weighted-interval} and the estimates below, let $c_{1}>0$ be as in \Cref{lem:truncation}, and put $c:=\frac{1}{2}\min\{c_{0}^{1/3},c_{1}\}$. If $\beta\ge c_{0}$, then $0\le z\le c\beta^{-1/3}$ implies $0\le z\le 1/2$, so
\[
  \biggl|\frac{\Pp(W>z)}{1-\Phi(z)}-1\biggr|
  \le\frac{1}{1-\Phi(1/2)}
  \le\frac{1}{(1-\Phi(1/2))c_{0}}\,\beta(1+z^{3}).
\]
Assume now that $\beta<c_{0}$. To reduce to bounded summands, suppose that \eqref{eq:main-bound} holds with constants $(2c,C)$ whenever $X_{1},\ldots,X_{n}$ are bounded. For general $X_{1},\ldots,X_{n}$, set $T_{i,m}:=(-m)\vee(X_{i}\wedge m)$ and $\sigma_{m}^{2}:=\Var\bigl(\sum_{i=1}^{n}T_{i,m}\bigr)$. Since $\abs{T_{i,m}}\le\abs{X_{i}}$ and $\E X_{i}^{2}<\infty$, we have $\sigma_{m}^{2}\to\Var(W)=1$ and $\E T_{i,m}\to0$ as $m\to\infty$. For $m$ with $\sigma_{m}>0$, define $X_{i,m}:=(T_{i,m}-\E T_{i,m})/\sigma_{m}$ and $\alpha_{m}:=\alpha\sigma_{m}$, which are bounded and satisfy \eqref{eq:centering} and (LD1)--(LD2) with the same sets $A_{i},A_{ij}$. Because $e^{\alpha_{m}\abs{X_{i,m}}}=e^{\alpha\abs{T_{i,m}-\E T_{i,m}}}\le e^{\alpha\E\abs{X_{i}}}e^{\alpha\abs{X_{i}}}$, dominated convergence gives $M_{i,m}:=\E e^{\alpha_{m}\abs{X_{i,m}}}\to M_{i}$ and hence the corresponding parameter $\beta_{m}\to \beta>0$. For any $0\le z\le c\beta^{-1/3}$ and any continuity point $z'\in(z,2c\beta^{-1/3})$ of $W$, we have $z'\le 2c\beta_{m}^{-1/3}$ for all sufficiently large $m$, so
\[
  \biggl|\frac{\Pp(W>z')}{1-\Phi(z')}-1\biggr|
  =\lim_{m\to\infty}\biggl|\frac{\Pp\bigl(\sum_{i=1}^{n}X_{i,m}>z'\bigr)}{1-\Phi(z')}-1\biggr|
  \le\lim_{m\to\infty}C\beta_{m}\bigl(1+(z')^{3}\bigr)
  =C\beta\bigl(1+(z')^{3}\bigr),
\]
and letting $z'\downarrow z$ gives \eqref{eq:main-bound} by right-continuity. It therefore suffices to assume below that $X_{1},\ldots,X_{n}$ are bounded, $\beta\le c_{0}$, and $0\le z\le c_{1}\beta^{-1/3}$.

Take $t=z$ in \eqref{eq:sec4-GHL}, let $Z\sim N(0,1)$, and define
\[
  g_{z,x}(v):=e^{-z(v-x)}\1_{\{v>x\}}\quad(x,v\in\R),\qquad
  D_{z}:=\sup_{x\in\R}\bigl|\E_{G_{z}}g_{z,x}(W_{G_{z}}-z)-\E g_{z,x}(Z)\bigr|.
\]
For any $u\in\R$ with $\abs{u}\le \beta(1+z)^{2}$, we have $z\abs{u}\le C$, $e^{-zu}\E g_{z,u}(Z)=\E[e^{-zZ}\1_{\{Z>u\}}]=e^{z^{2}/2}\bigl(1-\Phi(z+u)\bigr)$, and
\[
  \bigl|e^{-zu}\E g_{z,u}(Z)-e^{z^{2}/2}\bigl(1-\Phi(z)\bigr)\bigr|
  =\bigl|\E\bigl[e^{-zZ}(\1_{\{Z>u\}}-\1_{\{Z>0\}})\bigr]\bigr|
  \le e^{z\abs{u}}\Pp\bigl(\abs{Z}\le\abs{u}\bigr)
  \le C\abs{u}.
\]
Using $\{W>z\}\subseteq\{W_{G_{z}}>z-\beta(1+z)^{2}\}\cup\{W>z,\,\abs{W-W_{G_{z}}}>\beta(1+z)^{2}\}$ together with \eqref{eq:lem1-cgf} and \eqref{eq:lem2-WH}, we obtain
\begin{align*}
  \Pp(W>z)
  &\le\Pp\bigl(W_{G_{z}}>z-\beta(1+z)^{2}\bigr)
      +\Pp\bigl(W>z,\,\abs{W-W_{G_{z}}}>\beta(1+z)^{2}\bigr)\\
  &\le(\E e^{zW_{G_{z}}})e^{-z^{2}}\Bigl(e^{z\beta(1+z)^{2}}\E_{G_{z}}g_{z,-\beta(1+z)^{2}}(W_{G_{z}}-z)\Bigr)\\
  &\quad+(\E e^{zW})e^{-z^{2}}\Pp_{z}\bigl(\abs{W-W_{G_{z}}}>\beta(1+z)^{2}\bigr)\\
  &\le(\E e^{zW_{G_{z}}})e^{-z^{2}}\Bigl(e^{z\beta(1+z)^{2}}\E g_{z,-\beta(1+z)^{2}}(Z)+e^{z\beta(1+z)^{2}}D_{z}\Bigr)
      +Ce^{-z^{2}/2}\beta^{2}\\
  &\le\bigl(e^{-z^{2}/2}\E e^{zW_{G_{z}}}\bigr)\bigl(1-\Phi(z)\bigr)
      +Ce^{-z^{2}/2}\bigl(D_{z}+\beta(1+z)^{2}+\beta^{2}\bigr),
\end{align*}
and similarly, using $\{W_{G_{z}}>z+\beta(1+z)^{2}\}\subseteq\{W>z\}\cup\{W_{G_{z}}>z+\beta(1+z)^{2},\,\abs{W-W_{G_{z}}}>\beta(1+z)^{2}\}$,
\begin{align*}
  \Pp(W>z)
  &\ge\Pp\bigl(W_{G_{z}}>z+\beta(1+z)^{2}\bigr)
      -\Pp\bigl(W_{G_{z}}>z+\beta(1+z)^{2},\,\abs{W-W_{G_{z}}}>\beta(1+z)^{2}\bigr)\\
  &\ge(\E e^{zW_{G_{z}}})e^{-z^{2}}\Bigl(e^{-z\beta(1+z)^{2}}\E_{G_{z}}g_{z,\beta(1+z)^{2}}(W_{G_{z}}-z)\Bigr)\\
  &\quad-(\E e^{zW_{G_{z}}})e^{-z(z+\beta(1+z)^{2})}\Pp_{G_{z}}\bigl(\abs{W-W_{G_{z}}}>\beta(1+z)^{2}\bigr)\\
  &\ge\bigl(e^{-z^{2}/2}\E e^{zW_{G_{z}}}\bigr)\bigl(1-\Phi(z)\bigr)
      -Ce^{-z^{2}/2}\bigl(D_{z}+\beta(1+z)^{2}+\beta^{2}\bigr).
\end{align*}
Since \eqref{eq:lem1-cgf} and \eqref{eq:lem2-var-V} imply
\begin{align*}
  \bigl|\log\bigl(e^{-z^{2}/2}\E e^{zW_{G_{z}}}\bigr)\bigr|
  &\le\biggl|\log\E e^{zW_{G_{z}}}-\frac{z^{2}}{2}\Var(W_{G_{z}})\biggr|
      +\frac{z^{2}}{2}\bigl|\Var(W_{G_{z}})-1\bigr|\\
  &\le C\beta z^{3}+\frac{C\beta z^{2}(1+z)}{L}
   \le C\beta(1+z^{3}),
\end{align*}
we have $\bigl|e^{-z^{2}/2}\E e^{zW_{G_{z}}}-1\bigr|\le C\beta(1+z^{3})$. Dividing by $1-\Phi(z)\ge ce^{-z^{2}/2}/(1+z)$ gives
\begin{equation}\label{eq:thm-master-reduce}
  \begin{aligned}
      \biggl|\frac{\Pp(W>z)}{1-\Phi(z)}-1\biggr|
  &\le\bigl|e^{-z^{2}/2}\E e^{zW_{G_{z}}}-1\bigr|
     +C(1+z)\bigl(D_{z}+\beta(1+z)^{2}+\beta^{2}\bigr)\\
  &\le C\beta(1+z^{3})+C(1+z)D_{z}.
  \end{aligned}
\end{equation}
Thus \eqref{eq:main-bound} reduces to proving
\begin{equation}\label{eq:thm-Dz-goal}
  D_{z}\le C\beta(1+z)^{2}.
\end{equation}

To prove \eqref{eq:thm-Dz-goal}, observe first from $\1_{(a,b]}=g_{z,a}-g_{z,b}+z\int_{a}^{b}g_{z,x}\dd x$ and endpoint limits that for every bounded interval $I\subset\R$,
\begin{equation}\label{eq:thm-interval-Dz}
  \Pp_{G_{z}}(W_{G_{z}}-z\in I)\le\frac{\abs{I}}{\sqrt{2\pi}}+\bigl(2+z\abs{I}\bigr)D_{z}.
\end{equation}
Fix $x\in\R$ and $h>0$ with $zh\le1$, put $\psi_{y,h}(v):=\min\bigl\{1,\max\{0,(v-y)/h\}\bigr\}$, and define
\[
  \varphi_{x,h}^{-}(v):=e^{-z\max\{v-x,0\}}\psi_{x,h}(v),\qquad
  \varphi_{x,h}^{+}(v):=e^{-z\max\{v-x,-h\}}\psi_{x-h,h}(v).
\]
Since $\varphi_{x,h}^{-}\le g_{z,x}\le\varphi_{x,h}^{+}$ and $0\le\varphi_{x,h}^{+}-\varphi_{x,h}^{-}\le e\1_{[x-h,x+h]}$, we have
\begin{equation}\label{eq:thm-smooth-Dz}
  \bigl|\E_{G_{z}}g_{z,x}(W_{G_{z}}-z)-\E g_{z,x}(Z)\bigr|
  \le\frac{2e}{\sqrt{2\pi}}\,h
     +\max_{\pm}\bigl|\E_{G_{z}}\varphi_{x,h}^{\pm}(W_{G_{z}}-z)-\E\varphi_{x,h}^{\pm}(Z)\bigr|.
\end{equation}
Let $\varphi_{x}\in\{\varphi_{x,h}^{-},\varphi_{x,h}^{+}\}$, and let $\psi_{0}$ denote the corresponding ramp $\psi_{x,h}$ or $\psi_{x-h,h}$, which increases on an interval $I_{0}$, namely $[x,x+h]$ or $[x-h,x]$, of length $h$. Note that $0\le\varphi_{x}\le e$ and $\int_{\R}\varphi_{x}(w)\dd w\le(e+1)/z$ for $z>0$, so $\E\varphi_{x}(Z)\le C/(1+z)$. Let $f$ solve $f'(v)-vf(v)=\varphi_{x}(v)-\E\varphi_{x}(Z)$, given by
\[
  f(v)
  =e^{v^{2}/2}\int_{-\infty}^{v}\bigl(\varphi_{x}(w)-\E\varphi_{x}(Z)\bigr)e^{-w^{2}/2}\dd w
  =-e^{v^{2}/2}\int_{v}^{\infty}\bigl(\varphi_{x}(w)-\E\varphi_{x}(Z)\bigr)e^{-w^{2}/2}\dd w.
\]
Using $w^{2}\ge v^{2}+(w-v)^{2}$ on $(-\infty,v]$ for $v\le0$ and on $[v,\infty)$ for $v>0$, together with $\int_{v}^{\infty}e^{-w^{2}/2}\dd w\le e^{-v^{2}/2}/v$ for $v>0$, we obtain
\[
  \norm{f}_{\infty}\le\frac{C}{1+z},\qquad
  \norm{f'}_{\infty}+\sup_{v\in\R}\abs{vf(v)}\le C.
\]
Putting $J(v):=f'(v)+zf(v)=(v+z)f(v)+\varphi_{x}(v)-\E\varphi_{x}(Z)$ therefore gives $\norm{J}_{\infty}\le C$ and, for all $v,y\in\R$,
\begin{equation}\label{eq:thm-J-inc}
  \bigl|J(v-y)-J(v)\bigr|
  \le C\bigl(1+z+\abs{v}\bigr)\abs{y}+e\bigl|\psi_{0}(v-y)-\psi_{0}(v)\bigr|.
\end{equation}

With $d_{0},\delta_{0},q_{0}$ from \Cref{lem:tilted-cgf}, fix a small absolute constant $\eta>0$ satisfying $\eta+d_{0}\sqrt{\eta\delta_{0}}\le q_{0}/8$, and set
\[
  G_{z,0}:=\bigl\{i\in G_{z}:(1+z)\omega(A_{i})\le\eta\bigr\},\qquad
  \mathcal P_{0}:=\bigl\{(i,j):i\in G_{z,0},\,j\in A_{i}\cap G_{z},\,(1+z)\omega(A_{ij})\le\eta\bigr\}.
\]
By \eqref{eq:lem1-subexp} and \eqref{eq:lem1-mass} with $\lambda=1+z$, Jensen's inequality implies $\E_{G_{z}}e^{8z\abs{W_{U\cap G_{z}}}}\le2$ whenever $(1+z)\omega(U)\le\eta$, while $\norm{X_{i}}_{p,G_{z}}\le C_{p}\omega_{i}$ and $\norm{X_{j}}_{p,G_{z}}\le C_{p}\omega_{j}$ for all $(i,j)\in\mathcal P_{0}$ and $p\ge1$. Using $\varphi_{x}(W_{G_{z}}-z)-\E\varphi_{x}(Z)=J(W_{G_{z}}-z)-W_{G_{z}}f(W_{G_{z}}-z)$, $\Var(W_{G_{z}})=\sum_{i\in G_{z}}\sum_{j\in A_{i}\cap G_{z}}\E(X_{i}X_{j})$, $\E_{G_{z}}\bigl[X_{i}e^{-zW_{A_{i}\cap G_{z}}}f(W_{G_{z}\setminus A_{i}}-z)\bigr]=0$ for $i\in G_{z,0}$, and \eqref{eq:thm-J-inc}, we decompose
\begin{align}
  &\bigl|\E_{G_{z}}\varphi_{x}(W_{G_{z}}-z)-\E\varphi_{x}(Z)\bigr|\notag\\
  &\quad=\Biggl|\bigl(1-\Var(W_{G_{z}})\bigr)\E_{G_{z}}J(W_{G_{z}}-z)
    -\sum_{i\in G_{z}\setminus G_{z,0}}\E_{G_{z}}\bigl[X_{i}f(W_{G_{z}}-z)\bigr]\notag\\
  &\qquad+\sum_{i\in G_{z}\setminus G_{z,0}}\sum_{j\in A_{i}\cap G_{z}}\E(X_{i}X_{j})\E_{G_{z}}J(W_{G_{z}}-z)\notag\\
  &\qquad-\sum_{i\in G_{z,0}}\sum_{\substack{j\in A_{i}\cap G_{z}\\ (i,j)\notin\mathcal P_{0}}}
     \int_{0}^{1}\E_{G_{z}}\bigl[X_{i}X_{j}e^{-uzW_{A_{i}\cap G_{z}}}J(W_{G_{z}}-z-uW_{A_{i}\cap G_{z}})\bigr]\dd u\notag\\
  &\qquad+\sum_{i\in G_{z,0}}\sum_{\substack{j\in A_{i}\cap G_{z}\\ (i,j)\notin\mathcal P_{0}}}
     \E(X_{i}X_{j})\E_{G_{z}}J(W_{G_{z}}-z)
    -\sum_{(i,j)\in\mathcal P_{0}}\E_{G_{z}}\bigl[Z_{ij}J(W_{G_{z}}-z)\bigr]\notag\\
  &\qquad+\sum_{(i,j)\in\mathcal P_{0}}\int_{0}^{1}
     \E_{G_{z}}\Bigl[X_{i}X_{j}\bigl(J(W_{G_{z}}-z)-e^{-uzW_{A_{i}\cap G_{z}}}J(W_{G_{z}}-z-uW_{A_{i}\cap G_{z}})\bigr)\Bigr]\dd u\Biggr|\notag\\
  &\quad\le R_{1}+R_{2}+R_{3}+R_{4}+R_{5},\label{eq:thm-R1-5}
\end{align}
where
\begin{align*}
  R_{1}&:=\bigl|1-\Var(W_{G_{z}})\bigr|\,\norm{J}_{\infty}
         +\sum_{i\in G_{z}\setminus G_{z,0}}\Biggl(\bigl|\E_{G_{z}}\bigl[X_{i}f(W_{G_{z}}-z)\bigr]\bigr|
          +\sum_{j\in A_{i}\cap G_{z}}\abs{\E(X_{i}X_{j})}\,\norm{J}_{\infty}\Biggr),\\
  R_{2}&:=\sum_{i\in G_{z,0}}\sum_{\substack{j\in A_{i}\cap G_{z}\\ (i,j)\notin\mathcal P_{0}}}
          \biggl(\int_{0}^{1}\bigl|\E_{G_{z}}\bigl[X_{i}X_{j}e^{-uzW_{A_{i}\cap G_{z}}}J(W_{G_{z}}-z-uW_{A_{i}\cap G_{z}})\bigr]\bigr|\dd u
          +\abs{\E(X_{i}X_{j})}\,\norm{J}_{\infty}\biggr),\\
  R_{3}&:=\sum_{(i,j)\in\mathcal P_{0}}\int_{0}^{1}
          \E_{G_{z}}\Bigl[\abs{X_{i}X_{j}}\Bigl(\abs{1-e^{-uzW_{A_{i}\cap G_{z}}}}\,\norm{J}_{\infty}
          +C\bigl(1+z+\abs{W_{G_{z}}-z}\bigr)\abs{W_{A_{i}\cap G_{z}}}\Bigr)\Bigr]\dd u,\\
  R_{4}&:=e\sum_{(i,j)\in\mathcal P_{0}}\int_{0}^{1}
          \E_{G_{z}}\Bigl[\abs{X_{i}X_{j}}\,\bigl|\psi_{0}(W_{G_{z}}-z-uW_{A_{i}\cap G_{z}})-\psi_{0}(W_{G_{z}}-z)\bigr|\Bigr]\dd u,\\
  R_{5}&:=\Biggl|\sum_{(i,j)\in\mathcal P_{0}}\E_{G_{z}}\bigl[Z_{ij}J(W_{G_{z}}-z)\bigr]\Biggr|.
\end{align*}

For $R_{1}$, since $(1+z)\omega(A_{i})>\eta$ for $i\in G_{z}\setminus G_{z,0}$, $\norm{f}_{\infty}\le C/(1+z)$, $\norm{X_{i}}_{1,G_{z}}\le C\omega_{i}\bigl(1+d_{0}(1+z)\omega(A_{i})\bigr)$ by \eqref{eq:lem1-subexp}, and \eqref{eq:lem2-var-V} holds, \eqref{eq:sec4-Ci-budget} gives
\[
  R_{1}
  \le\frac{C\beta(1+z)}{L}
     +\frac{C}{1+z}\sum_{i\in G_{z}\setminus G_{z,0}}\omega_{i}\bigl(1+d_{0}(1+z)\omega(A_{i})\bigr)
     +C\sum_{i\in G_{z}\setminus G_{z,0}}\omega_{i}\omega(A_{i})
  \le C\beta(1+z).
\]
For $R_{2}$, every pair $(i,j)$ in the sum satisfies $i\in G_{z,0}$, whence $\E_{G_{z}}e^{8z\abs{W_{A_{i}\cap G_{z}}}}\le2$ and $\norm{X_{i}}_{4,G_{z}}\le C\omega_{i}$, together with $(1+z)\omega(A_{ij})>\eta$. Moreover, $\norm{X_{j}}_{4,G_{z}}\le C\omega_{j}\bigl(1+d_{0}(1+z)\omega(C_{j})\bigr)\le C(1+z)\omega_{j}\omega(A_{ij})$ since $\omega(C_{j})\le\omega(A_{ij})$. H\"older's inequality and \eqref{eq:sec4-Ci-budget} thus give
\[
  R_{2}
  \le C(1+z)\sum_{i=1}^{n}\sum_{j\in A_{i}}\omega_{i}\omega_{j}\omega(A_{ij})
  \le C\beta(1+z).
\]
For $R_{3}$, by \eqref{eq:lem2-Lp} we have $\norm{W_{U\cap G_{z}}}_{4,G_{z}}\le C(1+z)\omega(U\cap G_{z})$ for any $U\subseteq[n]$, and by \eqref{eq:lem2-var-V} we have $\norm{W_{G_{z}}-z}_{2,G_{z}}\le C$. Using $\abs{1-e^{-x}}\le\abs{x}e^{\abs{x}}$, $\E_{G_{z}}e^{8z\abs{W_{A_{i}\cap G_{z}}}}\le2$, H\"older's inequality, and \eqref{eq:sec4-Ci-budget} yields
\[
  R_{3}
  \le C(1+z)^{2}\sum_{(i,j)\in\mathcal P_{0}}\omega_{i}\omega_{j}\omega(A_{i}\cap G_{z})
  \le C\beta(1+z)^{2}.
\]

We estimate $R_{4}$ and $R_{5}$ by considering two ranges of $z$.

\smallskip\noindent\emph{Case 1: $z\ge\sqrt{\log(e+\beta^{-1})}$.}
Choose $h:=C_{1}\beta L$ with a large absolute constant $C_{1}\ge1$, so that $zh\le C_{1}\beta zL\le 1$ for $c_{0}$ small. For every $(i,j)\in\mathcal P_{0}$, condition (LD2) gives $\E_{G_{z}}\bigl[Z_{ij}e^{-zW_{A_{ij}\cap G_{z}}}J(W_{G_{z}\setminus A_{ij}}-z)\bigr]=0$, so \eqref{eq:thm-J-inc} yields
\[
  R_{5}
  =\Biggl|\sum_{(i,j)\in\mathcal P_{0}}\E_{G_{z}}\Bigl[Z_{ij}\bigl(J(W_{G_{z}}-z)-e^{-zW_{A_{ij}\cap G_{z}}}J(W_{G_{z}\setminus A_{ij}}-z)\bigr)\Bigr]\Biggr|
  \le R_{51}+R_{52},
\]
where
\begin{align*}
  R_{51}&:=\sum_{(i,j)\in\mathcal P_{0}}\E_{G_{z}}\Bigl[\abs{Z_{ij}}\Bigl(\abs{1-e^{-zW_{A_{ij}\cap G_{z}}}}\,\norm{J}_{\infty}
           +C\bigl(1+z+\abs{W_{G_{z}}-z}\bigr)\abs{W_{A_{ij}\cap G_{z}}}\Bigr)\Bigr],\\
  R_{52}&:=e\sum_{(i,j)\in\mathcal P_{0}}\E_{G_{z}}\Bigl[\abs{Z_{ij}}\,\bigl|\psi_{0}(W_{G_{z}\setminus A_{ij}}-z)-\psi_{0}(W_{G_{z}}-z)\bigr|\Bigr].
\end{align*}
Just as for $R_{3}$, we have $R_{51}\le C\beta(1+z)^{2}$ since $\E_{G_{z}}e^{8z\abs{W_{A_{ij}\cap G_{z}}}}\le2$ for $(i,j)\in\mathcal P_{0}$. To bound $R_{4}$ and $R_{52}$ together, fix $(i,j)\in\mathcal P_{0}$, $u\in[0,1]$, and either $(P_{ij},U)=(X_{i}X_{j},A_{i})$ or $(P_{ij},U)=(Z_{ij},A_{ij})$. Let $C_{2}>0$ be the constant in \eqref{eq:lem2-avg}, and define the events
\[
  F_{ij}:=\bigl\{\abs{W_{U\cap G_{z}}}>C_{2}L\omega(U\cap G_{z})\bigr\}
          \cup\bigl\{\abs{W_{A_{ij}\cap G_{z}}}>C_{2}L\omega(A_{ij}\cap G_{z})\bigr\},
\]
\[
  E_{ij}:=\bigl\{\abs{W_{G_{z}\setminus A_{ij}}-z-x}\le h+2C_{2}L\omega(A_{ij}\cap G_{z})\bigr\}.
\]
Because $\psi_{0}$ is $(1/h)$-Lipschitz, takes values in $[0,1]$, and is constant on each component of $\R\setminus I_{0}$, the inclusion $I_{0}\subseteq[x-h,x+h]$ gives, on $F_{ij}^{c}$, $\abs{\psi_{0}(W_{G_{z}}-z-uW_{U\cap G_{z}})-\psi_{0}(W_{G_{z}}-z)}\le\gamma_{ij}\1_{E_{ij}}$ with $\gamma_{ij}:=\min\bigl\{1,C_{2}L\omega(U\cap G_{z})/h\bigr\}$. Moreover, by (LD2), $\E_{G_{z}}\bigl[\abs{P_{ij}}e^{-zW_{A_{ij}\cap G_{z}}}\1_{E_{ij}}\bigr]=(\E\abs{P_{ij}})\E_{G_{z}}\bigl[e^{-zW_{A_{ij}\cap G_{z}}}\1_{E_{ij}}\bigr]$, and $E_{ij}\subseteq\bigl\{\abs{W_{G_{z}}-z-x}\le h+3C_{2}L\omega(A_{ij}\cap G_{z})\bigr\}\cup\bigl\{\abs{W_{A_{ij}\cap G_{z}}}>C_{2}L\omega(A_{ij}\cap G_{z})\bigr\}$. Hence
\begin{align*}
  &\E_{G_{z}}\Bigl[\abs{P_{ij}}\,\bigl|\psi_{0}(W_{G_{z}}-z-uW_{U\cap G_{z}})-\psi_{0}(W_{G_{z}}-z)\bigr|\Bigr]\\
  &\quad\le\E_{G_{z}}\biggl[\abs{P_{ij}}\frac{\abs{W_{U\cap G_{z}}}}{h}\1_{F_{ij}}\biggr]
      +\gamma_{ij}\E_{G_{z}}\bigl[\abs{P_{ij}}\1_{E_{ij}}\bigr]\\
  &\quad\le\E_{G_{z}}\biggl[\abs{P_{ij}}\frac{\abs{W_{U\cap G_{z}}}}{h}\1_{F_{ij}}\biggr]
      +\E_{G_{z}}\Bigl[\bigl(\abs{P_{ij}}+\E\abs{P_{ij}}\bigr)\abs{1-e^{-zW_{A_{ij}\cap G_{z}}}}\Bigr]\\
  &\qquad+C\omega_{i}\omega_{j}\gamma_{ij}
       \Pp_{G_{z}}\bigl(\abs{W_{G_{z}}-z-x}\le h+3C_{2}L\omega(A_{ij}\cap G_{z})\bigr)\\
  &\qquad+C\omega_{i}\omega_{j}\gamma_{ij}
       \Pp_{G_{z}}\bigl(\abs{W_{A_{ij}\cap G_{z}}}>C_{2}L\omega(A_{ij}\cap G_{z})\bigr).
\end{align*}
Applying \eqref{eq:lem2-Lp}, \eqref{eq:lem2-avg}, and \eqref{eq:thm-interval-Dz}, and using $\gamma_{ij}\bigl(h+3C_{2}L\omega(A_{ij}\cap G_{z})\bigr)\le 4C_{2}L\omega(A_{ij}\cap G_{z})$, $\gamma_{ij}\le C_{2}L\omega(A_{ij}\cap G_{z})/h$, and \eqref{eq:sec4-Ci-budget} when summing over $(i,j)\in\mathcal P_{0}$, we obtain
\[
  R_{4}+R_{52}
  \le\frac{C\beta(1+z+L)e^{-L/2}}{h}+C\beta(1+z)^{2}+C\beta L+C\beta L\Bigl(\frac{1}{h}+z\Bigr)D_{z}.
\]
Combining \eqref{eq:thm-smooth-Dz}, \eqref{eq:thm-R1-5}, and the bounds for $R_{1},R_{2},R_{3},R_{51},R_{4}+R_{52}$, and taking the supremum over $x\in\R$ gives
\[
  D_{z}
  \le Ch+C\beta(1+z)^{2}+C\beta L+C\beta L\Bigl(\frac{1}{h}+z\Bigr)D_{z}
     +\frac{C\beta(1+z+L)e^{-L/2}}{h}.
\]
Choosing $C_{1}$ sufficiently large in $h=C_{1}\beta L$ and $c_{0}$ sufficiently small ensures $C\beta L(h^{-1}+z)\le 1/2$ and $e^{-L/2}\le \beta^{2}$, whence $D_{z}\le C\beta\bigl((1+z)^{2}+L\bigr)\le C\beta(1+z)^{2}$ for $z\ge\sqrt{\log(e+\beta^{-1})}$.

\smallskip\noindent\emph{Case 2: $0\le z\le\sqrt{\log(e+\beta^{-1})}$.}
Choose $h:=\beta$, so that $zh\le 1$ for $c_{0}$ small. Split $R_{5}$ using (LD2) on pairs with $\omega(A_{ij})>\beta$ and \eqref{eq:thm-J-inc} as
\begin{align*}
  R_{5}
  &\le\Biggl|\E_{G_{z}}\Biggl[J(W_{G_{z}}-z)\sum_{\substack{(i,j)\in\mathcal P_{0}\\ \omega(A_{ij})\le \beta}}Z_{ij}\Biggr]\Biggr|\\
  &\quad+\sum_{\substack{(i,j)\in\mathcal P_{0}\\ \omega(A_{ij})>\beta}}
       \E_{G_{z}}\Bigl[\abs{Z_{ij}}\Bigl(\abs{1-e^{-zW_{A_{ij}\cap G_{z}}}}\,\norm{J}_{\infty}
       +C\bigl(1+z+\abs{W_{G_{z}}-z}\bigr)\abs{W_{A_{ij}\cap G_{z}}}\Bigr)\Bigr]\\
  &\quad+e\sum_{\substack{(i,j)\in\mathcal P_{0}\\ \omega(A_{ij})>\beta}}
       \E_{G_{z}}\Bigl[\abs{Z_{ij}}\,\bigl|\psi_{0}(W_{G_{z}\setminus A_{ij}}-z)-\psi_{0}(W_{G_{z}}-z)\bigr|\Bigr]
  =:R'_{51}+R'_{52}+R'_{53}.
\end{align*}
For $R'_{51}$, since $z\beta\le\eta_{*}$ for $c_{0}$ small, Cauchy--Schwarz and \Cref{lem:pair-l2} with $K=1$ yield $R'_{51}\le C\beta(1+z)$. For $R'_{52}$, the same estimate as for $R_{3}$ yields $R'_{52}\le C\beta(1+z)^{2}$.

For $R_{4}$ and $R'_{53}$, fix $(i,j)\in\mathcal P_{0}$, $u\in[0,1]$, and either $(P_{ij},U)=(X_{i}X_{j},A_{i})$ or $(P_{ij},U)=(Z_{ij},A_{ij})$ with $\omega(A_{ij})>\beta$. Since $\abs{uW_{U\cap G_{z}}}\le\sum_{k\in U\cap G_{z}}\abs{X_{k}}$, $\psi_{0}$ is $(1/\beta)$-Lipschitz and $[0,1]$-valued, and $\psi_{0}(W_{G_{z}}-z-uW_{U\cap G_{z}})\ne\psi_{0}(W_{G_{z}}-z)$ implies $\operatorname{dist}(W_{G_{z}}-z,I_{0})\le\sum_{k\in U\cap G_{z}}\abs{X_{k}}$, we have, with $K_{r,I_{0}}$ as in \eqref{eq:lem4-kernel},
\[
  \bigl|\psi_{0}(W_{G_{z}}-z-uW_{U\cap G_{z}})-\psi_{0}(W_{G_{z}}-z)\bigr|
  \le\frac{\omega(U)}{\beta+\omega(U)}
     \Biggl(1+\frac{1}{\omega(U)}\sum_{k\in U\cap G_{z}}\abs{X_{k}}\Biggr)^{3}
     K_{\beta+\omega(U),I_{0}}(W_{G_{z}}-z).
\]
By Young's and Jensen's inequalities,
\[
  \abs{P_{ij}}\Biggl(1+\frac{1}{\omega(U)}\sum_{k\in U\cap G_{z}}\abs{X_{k}}\Biggr)^{3}
  \le C\omega_{i}\omega_{j}\Biggl(1+\frac{\abs{X_{i}}^{5}}{\omega_{i}^{5}}
      +\frac{\abs{X_{j}}^{5}}{\omega_{j}^{5}}
      +\frac{1}{\omega(U)}\sum_{k\in U\cap G_{z}}\omega_{k}\frac{\abs{X_{k}}^{5}}{\omega_{k}^{5}}\Biggr).
\]
Integrating \eqref{eq:lem4-interval} of \Cref{lem:weighted-interval} against \eqref{eq:lem4-kernel} with $\abs{I_{0}}=\beta$ and $r=\beta+\omega(U)$ gives
\begin{align*}
  &\E_{G_{z}}\Bigl[\abs{P_{ij}}\,\bigl|\psi_{0}(W_{G_{z}}-z-uW_{U\cap G_{z}})-\psi_{0}(W_{G_{z}}-z)\bigr|\Bigr]\\
  &\quad\le C(1+z)\omega_{i}\omega_{j}\Biggl(\omega(U)+e_{i}+e_{j}
      +\frac{1}{\omega(U)}\sum_{k\in U\cap G_{z}}\omega_{k}e_{k}\Biggr).
\end{align*}
When $U=A_{i}$, using $e_{i}\le\omega(A_{i})$, $e_{j}\le\omega(A_{ij})$, $\sum_{j\in A_{i}}\omega_{j}=\omega(A_{i})$, and \eqref{eq:sec4-Ci-budget} gives
\[
  R_{4}
  \le C(1+z)\sum_{i=1}^{n}\sum_{j\in A_{i}}\omega_{i}\omega_{j}
      \bigl(\omega(A_{i})+\omega(A_{ij})\bigr)
     +C(1+z)\sum_{i=1}^{n}\sum_{k\in A_{i}}\omega_{i}\omega_{k}\omega(C_{k})
  \le C\beta(1+z).
\]
When $U=A_{ij}$ with $\omega(A_{ij})>\beta$, using $e_{i}+e_{j}\le 2\omega(A_{ij})$ and $\omega(A_{ij})^{-1}\sum_{k\in A_{ij}\cap G_{z}}\omega_{k}e_{k}\le C\beta^{2}/\beta\le C\omega(A_{ij})$ from \Cref{lem:weighted-interval} together with \eqref{eq:sec4-Ci-budget} gives $R'_{53}\le C\beta(1+z)$. Combining \eqref{eq:thm-smooth-Dz} at $h=\beta$, \eqref{eq:thm-R1-5}, and the estimates for $R_{1},\ldots,R_{4}$ and $R'_{51},R'_{52},R'_{53}$ yields \eqref{eq:thm-Dz-goal} for $0\le z\le\sqrt{\log(e+\beta^{-1})}$ as well. Substituting \eqref{eq:thm-Dz-goal} into \eqref{eq:thm-master-reduce} completes the proof of \Cref{thm:main}.
\end{proof}

\section{Proofs of Theorems~\ref{thm:dependency-graph},
\ref{thm:constrained-U} and~\ref{thm:rademacher-hypergraph}}
\label{sec:proofs}
In this section, we prove Theorems~\ref{thm:dependency-graph},
\ref{thm:constrained-U} and~\ref{thm:rademacher-hypergraph}
by applying \Cref{thm:main}.
\subsection{Proof of Theorem~\ref{thm:dependency-graph}}\label{subsec:proof-dependency-graph}

\begin{proof}
Identify $V$ with $[n]$, where $n=\abs{V}$.
Take $A_{i}:=\Gamma(i)$ for $i\in V$ and $A_{ij}:=\Gamma(i)\cup\Gamma(j)$ for $j\in\Gamma(i)$. No edge of $G$ joins $i$ to a vertex outside $\Gamma(i)$, and no edge joins $\{i,j\}$ to a vertex outside $\Gamma(i)\cup\Gamma(j)$. Thus (LD1) and (LD2) follow from the definition of a dependency graph. Since $G$ is undirected, the weighted sum of the $M_{j}$ terms in $\alpha^{3}\beta$ equals that of the $M_{i}$ terms, namely $\alpha^{3}\beta_{G}$. For the $M_{k}$ terms,
\begin{align*}
 \sum_{i\in V}\sum_{j\in\Gamma(i)}\sum_{k\in\Gamma(i)\cup\Gamma(j)}M_{k}
 &\le 2\sum_{i\in V}\abs{\Gamma(i)}\sum_{k\in\Gamma(i)}M_{k}\\
 &=2\sum_{k\in V}M_{k}\sum_{i\in\Gamma(k)}\abs{\Gamma(i)}
 \le 2\alpha^{3}\beta_{G}.
\end{align*}
The first inequality follows by splitting the neighborhood union and interchanging $i$ and $j$. Thus $\beta\le4\beta_{G}$, and \Cref{thm:main} gives \eqref{eq:dependency-graph-individual}.
\end{proof}

\subsection{Proof of Theorem~\ref{thm:constrained-U}}\label{subsec:proof-constrained-U}

\begin{proof}
Fix $n$ with $\sigma_{n}>0$. For each
$\mathbf i=(i_{1},\ldots,i_{\ell})\in\cI_{n}(\mathbf d)$, put
\begin{equation}\label{eq:constrained-Yi-normalized}
 Y_{\mathbf i}:=
 \frac{f(X_{i_{1}},\ldots,X_{i_{\ell}})
       -\E f(X_{i_{1}},\ldots,X_{i_{\ell}})}
      {n^{r_{\mathbf d}-1/2}\sigma_{n}}.
\end{equation}
Then $W_{n}=\sum_{\mathbf i\in\cI_{n}(\mathbf d)}Y_{\mathbf i}$,
$\E Y_{\mathbf i}=0$ for every $\mathbf i$ and $\Var(W_{n})=1$.
With $\alpha_{n}=t_{0}n^{r_{\mathbf d}-1/2}\sigma_{n}$,
\eqref{eq:constrained-cramer} gives
\[
 M_{\mathbf i}=\E e^{\alpha_{n}\abs{Y_{\mathbf i}}}\le b_{0},
 \qquad \mathbf i\in\cI_{n}(\mathbf d).
\]

For $\mathbf i\in\cI_{n}(\mathbf d)$, write
$s(\mathbf i):=\{i_{1},\ldots,i_{\ell}\}$ and take
\begin{equation}\label{eq:constrained-neighborhoods}
 A_{\mathbf i}:=\bigl\{\mathbf j\in\cI_{n}(\mathbf d):
 j_{q}\in\Gamma_{H_{n}}(i_{p})\text{ for some }p,q\in[\ell]\bigr\},
 \qquad
 A_{\mathbf i\mathbf j}:=A_{\mathbf i}\cup A_{\mathbf j}
 \quad(\mathbf j\in A_{\mathbf i}).
\end{equation}
If $\mathbf j\in A_{\mathbf i}$, then by
\eqref{eq:constrained-neighborhoods} the sets
$s(\mathbf i)\cup s(\mathbf j)$ and
$\bigcup_{\mathbf k\notin A_{\mathbf i\mathbf j}}s(\mathbf k)$
are disjoint and no edge of $H_{n}$ joins them.
Thus the corresponding observation vectors are independent,
and hence so are $(Y_{\mathbf i},Y_{\mathbf j})$ and
$(Y_{\mathbf k})_{\mathbf k\notin A_{\mathbf i\mathbf j}}$.
This verifies (LD2). Since $\mathbf i\in A_{\mathbf i}$ and
$A_{\mathbf i\mathbf i}=A_{\mathbf i}$, taking $\mathbf j=\mathbf i$
gives (LD1).

To bound $\beta$, recall that the positions
$1,\ldots,\ell$ split into $r_{\mathbf d}$ blocks at the gaps
with $d_{j}=\infty$. There are at most
$\prod_{j:d_{j}<\infty}d_{j}$ choices for the gaps within the
blocks. Once these gaps are fixed, each block is determined by
any one of its coordinates. A given $i\in[n]$ can occupy one of
$\ell$ positions, leaving at most $n$ choices for the first
coordinate of each of the other $r_{\mathbf d}-1$ blocks. Hence
\[
 N_{i}:=\#\{\mathbf j\in\cI_{n}(\mathbf d):i\in s(\mathbf j)\}
 \le Cn^{r_{\mathbf d}-1},\qquad i\in[n].
\]
Every $\mathbf i\in A_{\mathbf j}$, including
$\mathbf j$ itself, contains an index in $\Gamma_{H_{n}}(j_{p})$
for some $p\in[\ell]$. Thus
\[
 \abs{A_{\mathbf j}}
 \le\sum_{p=1}^{\ell}\sum_{i\in\Gamma_{H_{n}}(j_{p})}N_{i}
 \le Cn^{r_{\mathbf d}-1}\sum_{p=1}^{\ell}\abs{\Gamma_{H_{n}}(j_{p})}.
\]
By the Cauchy--Schwarz inequality and the bound on $N_{i}$,
\begin{equation}\label{eq:constrained-d-count}
 \begin{aligned}
 \sum_{\mathbf j\in\cI_{n}(\mathbf d)}\abs{A_{\mathbf j}}^{2}
 &\le Cn^{2r_{\mathbf d}-2}
    \sum_{\mathbf j\in\cI_{n}(\mathbf d)}\sum_{p=1}^{\ell}\abs{\Gamma_{H_{n}}(j_{p})}^{2}\\
 &= Cn^{2r_{\mathbf d}-2}\sum_{i=1}^{n}N_{i}\abs{\Gamma_{H_{n}}(i)}^{2}\\
 &\le Cn^{3r_{\mathbf d}-3}\sum_{i=1}^{n}\abs{\Gamma_{H_{n}}(i)}^{2}.
 \end{aligned}
\end{equation}
Since $H_{n}$ is undirected, $\mathbf j\in A_{\mathbf i}$ if and
only if $\mathbf i\in A_{\mathbf j}$. Using $M_{\mathbf i}\le b_{0}$
and $\abs{A_{\mathbf i\mathbf j}}\le\abs{A_{\mathbf i}}+\abs{A_{\mathbf j}}$
in \eqref{eq:B0-def} with $\alpha=\alpha_{n}$, we obtain
\begin{equation}\label{eq:constrained-beta}
 \begin{aligned}
 \beta
 &\le\frac{3b_{0}}{\alpha_{n}^{3}}
    \sum_{\mathbf i\in\cI_{n}(\mathbf d)}\sum_{\mathbf j\in A_{\mathbf i}}
    \bigl(\abs{A_{\mathbf i}}+\abs{A_{\mathbf j}}\bigr)
  =\frac{6b_{0}}{\alpha_{n}^{3}}
    \sum_{\mathbf j\in\cI_{n}(\mathbf d)}\abs{A_{\mathbf j}}^{2}\\
 &\le\frac{C}{n^{3/2}\sigma_{n}^{3}}
    \sum_{i=1}^{n}\abs{\Gamma_{H_{n}}(i)}^{2}
 =C\Delta_{n},
 \end{aligned}
\end{equation}
where the last inequality follows from \eqref{eq:constrained-d-count}
and $\alpha_{n}=t_{0}n^{r_{\mathbf d}-1/2}\sigma_{n}$.
Applying \Cref{thm:main} to $(Y_{\mathbf i})_{\mathbf i\in\cI_{n}(\mathbf d)}$
and using \eqref{eq:constrained-beta} gives \eqref{eq:constrained-U-general}.
\end{proof}

\subsection{Proof of Theorem~\ref{thm:rademacher-hypergraph}}\label{subsec:proof-rademacher}

\begin{proof}
Index the summands in \Cref{thm:main} by $\mathcal F$, and take $A_{S}=\mathcal M_{v(S)}$ and $A_{ST}$ as in \eqref{eq:rademacher-neighborhoods}. By construction, $S\in A_{S}\subseteq A_{ST}\subseteq\mathcal F$ for every $S\in\mathcal F$ and $T\in A_{S}$.

To verify \textup{(LD1)}, fix $S\in\mathcal F$ and write $v:=v(S)$. Condition on all signs except $\xi_{v}$ and all coefficients except $Z_{S}$. Since $v\in S$, sign symmetry implies that the conditional law of $X_{S}$ equals its unconditional law, namely that of $Z_{S}\xi_{v}$. For $U\notin A_{S}$, we have $v\notin U$, so $X_{U}$ is measurable with respect to the conditioning variables. Hence $X_{S}$ is independent of $(X_{U})_{U\notin A_{S}}$.

For \textup{(LD2)}, fix $T\in A_{S}$. If $T=S$, then $A_{ST}=A_{S}$ by \eqref{eq:rademacher-neighborhoods}, so \textup{(LD2)} follows from \textup{(LD1)} since $\sigma(X_{S},X_{S})=\sigma(X_{S})$.

Suppose now that $T\ne S$ and write $w:=w(S,T)$. Then $v\in S\cap T$, $w\in S\triangle T$ with $w\ne v$, and $A_{ST}=\mathcal M_{v}\cup\mathcal M_{w}$. Let
\[
 \mathcal G:=\sigma(\xi_{u}:u\notin\{v,w\})\vee
              \sigma(Z_{U}:U\in\mathcal F\setminus A_{ST}).
\]
Every $U\notin A_{ST}$ is disjoint from $\{v,w\}$, so $(X_{U})_{U\notin A_{ST}}$ is $\mathcal G$-measurable. Up to interchanging $S$ and $T$,
\[
 (Y_{S}(\xi),Y_{T}(\xi))=(a\xi_{v},b\xi_{v}\xi_{w})
\]
for some $\mathcal G$-measurable signs $a,b\in\{-1,1\}$. For fixed $a,b\in\{-1,1\}$, the map $(\xi_{v},\xi_{w})\mapsto(a\xi_{v},b\xi_{v}\xi_{w})$ is a bijection on $\{-1,1\}^{2}$. Thus the conditional law of $(Y_{S}(\xi),Y_{T}(\xi))$ given $\mathcal G$ is uniform on $\{-1,1\}^{2}$.

Since $S,T\in A_{ST}$, the pair $(Z_{S},Z_{T})$ is independent of $\mathcal G\vee\sigma(\xi_{v},\xi_{w})$. It follows that the conditional law of $(X_{S},X_{T})$ given $\mathcal G$ equals its unconditional law. Hence $(X_{S},X_{T})$ is independent of $(X_{U})_{U\notin A_{ST}}$, proving \textup{(LD2)}.

With these neighborhoods, $\beta$ in \eqref{eq:B0-def} equals $\beta_{\mathcal F}$, so \Cref{thm:main} yields \eqref{eq:rademacher-bound}.
\end{proof}

\section*{Use of AI tools}

The present work builds on preliminary results obtained by the authors. AI tools (including OpenAI Codex) were used to assist in strengthening these results, developing and checking parts of the proofs, and improving the exposition. The authors take full responsibility for the content of this paper.

\bibliographystyle{abbrvnat}
\begingroup
\def\doi#1.{\unskip\unskip}
\bibliography{dependency_graph_moderate_deviations}
\endgroup
\end{document}